\documentclass[11pt]{article}

\usepackage[a4paper,margin=1in]{geometry}
\usepackage[T1]{fontenc}
\usepackage[british]{babel}
\usepackage[sc]{mathpazo}
\usepackage{amsmath,amsthm,amssymb,mathtools}
\usepackage{mathrsfs}
\usepackage{booktabs,array}
\usepackage{microtype}
\usepackage{xcolor}
\usepackage{graphicx}
\usepackage{tikz}
\usetikzlibrary{arrows.meta,calc,positioning}
\usepackage{placeins}
\usepackage{needspace}
\usepackage{enumerate}
\usepackage{float}
\usepackage{caption}
\usepackage{setspace}
\usepackage[hidelinks]{hyperref}

\newtheorem{maintheorem}{Theorem}

\newtheorem{theorem}{Theorem}[section]

\newtheorem{lemma}[theorem]{Lemma}
\newtheorem{corollary}[theorem]{Corollary}
\theoremstyle{definition}
\newtheorem{definition}[theorem]{Definition}
\theoremstyle{remark}
\newtheorem{remark}[theorem]{Remark}
\numberwithin{equation}{section}

\newcommand{\R}{\mathbb{R}}
\newcommand{\N}{\mathbb{N}}

\newcommand{\Pp}{\mathscr P_p}
\newcommand{\D}{\mathcal D}
\DeclareMathOperator{\supp}{supp}

\newcommand{\Ptwo}{\mathscr P_2}
\DeclareMathOperator{\Isom}{Isom}

\newlength{\normalparindent}
\AtBeginDocument{\setlength{\normalparindent}{\parindent}}

\title{The metric and convex structures\\of Wasserstein spaces}
\author{David Lenze}
\date{}

\begin{document}
\maketitle
\begin{spacing}{1.15}

\begin{abstract}
We prove that, for $1<p<\infty$, every isometry of the $p$-Wasserstein space over any geodesic Polish space preserves both the set of Dirac measures and the set of two-point measures. Dirac measures are recognized by contact with averages of distance potentials, and two-point measures by the defect between independent and optimal transport costs. Combined with the recent two-point reduction theorem of Alattar, Che and the author, this yields isometric rigidity for any such space when $p\neq 2$, and at $p=2$ precisely when the base admits no non-trivial Hilbert space factor. In the remaining quadratic case, we determine the full isometry group and show that every isometry is shape-preserving unless the base is isometric to the real line. In all cases the Wasserstein space determines its underlying base up to isometry.
\end{abstract}

\section{Introduction}

Fix $1<p<\infty$ and let $(\Pp(X),W_p)$ be the $p$-Wasserstein space over a Polish metric space $(X,d)$. Write
\[
 A_k(X)=\{\mu\in\Pp(X):|\supp\mu|=k\},\qquad \D(X)=A_1(X).
\]
We call $\Pp(X)$ \emph{isometrically rigid} if every self-isometry of $\Pp(X)$ arises as a push-forward $f_\#$ for some isometry $f \colon X \to X$. A real Hilbert space $H$ is a \emph{Hilbert space factor} of $X$ if
$X\cong Y\times_2 H$ for some metric space $Y$, where $\times_2$
denotes the Euclidean product metric. Thus $X$ admits a non-trivial
Hilbert space factor if and only if it splits off a line.

In joint work \cite[Theorem~1.1]{ACL26}, the author reduced the question of isometric rigidity of $\Pp(X)$ to the preservation of the set $A_2(X)$ of two-point measures, assuming that $X$ is geodesic and that either $p\neq 2$ or $X$ admits no non-trivial Hilbert space factor.
In this article, the remaining recognition problem is settled for every geodesic Polish space.

\begin{maintheorem}\label{thm:main}
Let $1<p<\infty$, let $X$ be a non-empty geodesic Polish space
and let $Y$ be a non-empty Polish space. Every isometry
$\Phi:\Pp(X)\to\Pp(Y)$ maps $A_2(X)$ onto $A_2(Y)$.
\end{maintheorem}

For any Polish space $X$ with at least two points,
$\D(X)=\overline{A_2(X)}\setminus A_2(X)$ in the Wasserstein
topology. Thus any isometry as in Theorem~\ref{thm:main} also
preserves the set of Dirac measures. Restricting it to this set
we obtain the following.

\begin{maintheorem}\label{thm:recovery}
Let $1<p<\infty$ and let $X$ be a non-empty geodesic Polish space.
Then for every non-empty Polish space $Y$ we have
\[
 \Pp(X)\cong\Pp(Y)\quad\Longleftrightarrow\quad X\cong Y.
\]
\end{maintheorem}

\Needspace{6\baselineskip}
Combining Theorem~\ref{thm:main} with
\cite[Theorem~1.1]{ACL26} gives the following.

\begin{maintheorem}\label{thm:rigidity}
Let $1<p<\infty$ and let $X$ be a non-empty geodesic Polish space.
If $p=2$, assume that $X$ admits no non-trivial Hilbert space
factor. Then, for any non-empty Polish space $Y$, every isometry
$\Phi:\Pp(X)\to\Pp(Y)$ is the push-forward of a unique isometry
$f:X\to Y$.
\end{maintheorem}
\begin{proof}
Let $\Phi:\Pp(X)\to\Pp(Y)$ be an isometry. As observed after
Theorem~\ref{thm:main}, $\Phi$ maps $\D(X)$ onto $\D(Y)$ and
therefore restricts to an isometry $f:X\to Y$ with
$\Phi(\delta_x)=\delta_{f(x)}$. The self-isometry
$\Psi=(f^{-1})_\#\circ\Phi$ of $\Pp(X)$ preserves $A_2(X)$ by
Theorem~\ref{thm:main}, so by \cite[Theorem~1.1]{ACL26} it is
the push-forward of an isometry of $X$. Since $\Psi$ fixes every
Dirac measure, this isometry is the identity, and hence
$\Phi=f_\#$. Uniqueness follows by evaluating on Dirac measures.
\end{proof}

Notice that we did not need to assume that $Y$ is geodesic. It is automatically so, since
by \cite[Theorem~2(1)]{BMNN26} $Y$ is
geodesic if and only if $\Pp(Y)$ is.

It remains to describe the isometries when $p=2$ and $X$ admits
a non-trivial Hilbert space factor. Foertsch, Lytchak and Soultanis
\cite[Theorem~1.1]{FLS25} show that every complete metric space
admits a canonical splitting
\[
 X=Y\times_2 H
\]
where $H$ is the maximal Hilbert space factor, possibly
zero-dimensional, and $Y$ does not split off a line.

A self-isometry $\Phi$ of $\Ptwo(X)$ is \emph{shape-preserving} if
for every $\mu$ there exists $f_\mu\in\Isom(X)$ such that
$\Phi(\mu)=(f_\mu)_\#\mu$.

Let $m_\mu=\int h\,d\mu(y,h)$ be the \emph{barycentre} of the
$H$-marginal of $\mu$. For $U\in\mathrm O(H)$ define
\[
 \mathcal R_U(\mu)
 =\bigl((y,h)\mapsto (y,m_\mu+U(h-m_\mu))\bigr)_\#\mu .
\]
Thus $\mathcal R_U$ acts on each measure by the same orthogonal
transformation about its own barycentre~\cite{Klo10,ACL26}.
In particular, it fixes every Dirac measure.

\begin{maintheorem}\label{thm:group}
Let $X=Y\times_2 H$ be a non-empty geodesic Polish space with
the above splitting and $X\not\cong\R$. Then every self-isometry
of $\Ptwo(X)$ is shape-preserving. More precisely,
\[
 \Isom(\Ptwo(X))\cong\Isom(X)\ltimes\mathrm O(H),
\]
where $\Isom(X)$ acts by push-forward and $\mathrm O(H)$ by the
maps $\mathcal R_U$.
If $f(y,h)=(g(y),Vh+b)$ with $g\in\Isom(Y)$, $V\in\mathrm O(H)$
and $b\in H$, then
\[
 f_\#\mathcal R_U(f^{-1})_\#=\mathcal R_{VUV^{-1}}.
\]
\end{maintheorem}

In particular, every isometry remains shape-preserving even when $H=\R$ and $Y$ is non-trivial. Thus, as for Riemannian manifolds~\cite{Len26}, Kloeckner's~\emph{exotic} isometries on $\Ptwo(\R)$ are unique to that setting and vanish as soon as another non-trivial metric factor is present.

\medskip
We finally record that the assumption that the base space is geodesic cannot be dropped in general. The flip isometry of $\mathscr P_1([0,1])$ which exchanges distribution and quantile functions \cite{GTV20} maps an interior Dirac measure to a two-point measure which by the above observation makes preservation of $A_2(X)$ impossible. For any $p>1$, the snowflake metric $d(x,y)=|x-y|^{1/p}$ on $[0,1]$ satisfies $W_{p,d}^p=W_{1,|\cdot|}$, thereby furnishing the same counterexamples \cite[Section~2]{GTV22}. Notice however that this is a failure of atomic preservation, not necessarily of recovery: the snowflaked interval still satisfies the recovery property \cite{BSTV26generic}.

\paragraph{The approach.}
In addition to its metric structure, $\Pp(X)$ carries a natural linear convex structure inherited from the vector space of finite signed Borel measures on $X$. The Dirac measures are precisely its extreme points, while the two-point measures are precisely the non-trivial convex combinations of two distinct extreme points. A Wasserstein isometry is affine if and only if it is the push-forward of a base isometry.
As the quadratic case illustrates, Wasserstein isometries need not
preserve the entire convex structure.

The guiding idea is to characterize progressively richer features
of the convex structure of $\Pp(X)$ purely in terms of the
Wasserstein metric. We begin with certain linear midpoints and
proceed to extreme points and a distinguished lattice of extreme
subsets, ultimately characterizing convex combinations of two
extreme points.
By virtue of their metric characterization, these features are then preserved under isometries.

Our starting point is the family of \emph{distance potentials}
$F_\mu=W_p^p(\mu,\cdot)$ on the Wasserstein space itself.
The pointwise order on this family is trivial, since
$F_\mu\leq F_\nu$ implies $\mu=\nu$. Non-trivial order relations
emerge, however, upon comparing these potentials with their
arithmetic averages. In Section~\ref{sec:dirac} we characterize
Dirac measures as precisely the points at which every such average
can be touched from below by a distance potential. The essential
step is to recover particular linear midpoints of probability
measures from metric inequalities by exploiting the
\emph{non-uniqueness} of optimal couplings.

As a consequence of this characterization of Dirac measures,
we show that the Wasserstein metric determines the
\emph{defect} $G$ between independent and optimal transport costs.
In Section~\ref{sec:pairs} we characterize two-point measures in
terms of $G$ alone. The zero sets of $G$ give rise to a polar
lattice of extreme subsets in which every two-point measure
generates an atom. Although measures with larger support may
generate the same atom, we can identify its two-point generators
using addition and the pointwise order on the functions
$\nu\mapsto G(\mu,\nu)$.

In our use of inequalities to study convex structures, we took
inspiration from the work of Artstein-Avidan and Milman~\cite{AM09,AM11}.
Furthermore, the polarity we introduce in Section~\ref{sec:pairs} is
closely related to the theory of cost dualities developed by Artstein-Avidan,
Sadovsky and Wyczesany~\cite{ASW23} (see Remark~\ref{rem:cost-duality}).
Finally, our approach also admits some points of comparison with
Karlsson's perspective on metric functional analysis~\cite{Kar21MFA,Kar21HB}
(see Section~\ref{subsec:obstruction}).

\paragraph{Relation to the literature.}
Kloeckner \cite{Klo10} initiated the study of Wasserstein isometries by
determining the full isometry group of $\mathscr P_2(\R^n)$. He showed
that non-rigid isometries arise by applying a fixed orthogonal
transformation to each measure about its own barycentre. For $n\geq2$,
these additional isometries, together with the push-forwards of base
isometries, generate the full isometry group. In particular, every
isometry is shape-preserving. Surprisingly,
on the real line, Kloeckner discovered a one-parameter group of exotic
isometries which do not preserve shapes. Even in this case, however,
he was able to characterize both Dirac and two-point measures
intrinsically \cite[Lemma~5.1]{Klo10}, showing in particular that even
exotic isometries preserve both sets. In subsequent joint work with
Bertrand \cite{BK16}, he proved rigidity of $\Ptwo(X)$ for complete,
locally compact $\mathrm{CAT}(0)$ spaces $X\not\cong\R$ that are
geodesically complete and satisfy the strict comparison inequality
for every non-degenerate triangle. They also established recovery
for quadratic Wasserstein spaces over geodesically complete bases,
assuming local compactness of one of them \cite[Theorem~1.2]{BK16}.
Here geodesic completeness is to be understood in the strong sense
that every geodesic segment extends to a globally minimizing geodesic
defined on all of $\R$.

In a complementary direction, Santos-Rodr\'iguez \cite{SR22} studied
the isometric rigidity of quadratic Wasserstein spaces over closed
Riemannian manifolds of strictly positive sectional curvature.
Geh\'er, Titkos and Virosztek \cite{GTV19,GTV20,GTV22,GTV23}
extended the study to exponents $p\neq2$ and to various singular
metric spaces. The example of the snowflaked interval above is due to them
\cite[Section~2]{GTV22}. More recently, Balogh, Kiss, Titkos and
Virosztek \cite{BKTV25} and Balogh, Str\"oher, Titkos and Virosztek
\cite{BSTV26generic,BSTV26norm} obtained further rigidity results
for normed spaces and generic compact metric spaces. Che,
Galaz-Garc\'ia, Kerin and Santos-Rodr\'iguez \cite{CGKS26} studied
isometric rigidity in several other settings, including half-cylinders
and spherical suspensions. Significantly, they showed that Kloeckner's
barycentric rotations persist for quadratic Wasserstein spaces over
products $Y\times_2 H$, where $Y$ is a proper metric space and $H$
a separable Hilbert space.

In \cite{Len26}, the author obtained a complete classification of the
isometries of quadratic Wasserstein spaces over complete connected
Riemannian manifolds. More precisely, if $M\not\cong\R$ has maximal
Euclidean factor $\R^k$, then every isometry of $\Ptwo(M)$ is uniquely
of the form $f_\#\circ\mathcal R_U$ with $f\in\Isom(M)$ and
$U\in\mathrm O(k)$, where $\mathcal R_U$ denotes the barycentric rotation by $U$ in the Euclidean factor. Through the de Rham decomposition theorem applied to metric product powers $M^m$, the proof also \emph{explains} why non-rigidity occurs
precisely when $M$ admits a non-trivial Euclidean factor.

Building on \cite{Len26} and recent work of Lytchak \cite{Lyt26},
Alattar, Che and the author \cite{ACL26} showed that, under the
hypotheses of Theorem~\ref{thm:rigidity}, a self-isometry of $\Pp(X)$
is induced by a base isometry if and only if it preserves $A_2(X)$.
The proof depends on showing that, when $X$ is not isometric to a real interval, the closures of the
rectifiable components of $A_2(X)$ are precisely the families
\[
 F_a=\{a\delta_x+(1-a)\delta_y:x,y\in X\},
 \qquad 0<a\leq\tfrac12.
\]
Their intrinsic length geometry then forces each $F_a$ to be preserved.

\subsection*{Preliminaries.}

We review some relevant preliminaries and set out our notation, deferring a more detailed treatment to \cite{Vil09}.  Throughout, fix $1<p<\infty$, and let $(X,d)$ be a \emph{Polish space}, meaning a complete and separable metric space.

The \emph{Wasserstein space} $\Pp(X)$ consists of the Borel
probability measures $\mu$ on $X$ with finite $p$-th moment, i.e.
\[\int d(x_0,x)^p\,d\mu(x)<\infty,\] for some, hence every, $x_0\in X$.
A \emph{coupling}, or \emph{transport plan}, between $\mu,\nu\in\Pp(X)$ is a
Borel probability measure $\pi$ on $X\times X$ with marginals $\mu$ and $\nu$;
its \emph{cost} is $\int c\,d\pi$, where $c=d^p$. Write $\Pi(\mu,\nu)$ for the
set of such couplings; it always contains the \emph{independent coupling} $\mu\otimes\nu$.
The \emph{Wasserstein metric} is
\[
 W_p(\mu,\nu)=\Bigl(\inf_{\pi\in\Pi(\mu,\nu)}\int_{X\times X}
   d(x,y)^p\,d\pi(x,y)\Bigr)^{1/p},
\]
and a coupling attaining the infimum is called \emph{optimal}. Optimal
couplings exist, $(\Pp(X),W_p)$ is again a Polish metric space, and
$W_p$-convergence implies weak convergence
\cite[Theorems~4.1, 6.9 and~6.18]{Vil09}. The only coupling between
$\delta_x$ and $\mu$ is $\delta_x\otimes\mu$; in particular, the
\emph{Dirac embedding} $x\mapsto\delta_x$ maps $X$ isometrically onto the set of Dirac measures $\D(X)$.
Isometries are assumed to be surjective; an isometry $f:X\to Z$ of Polish
metric spaces induces an isometry $f_\#:\Pp(X)\to\Pp(Z)$ by push-forward, for
push-forward by $f\times f$ is a cost-preserving bijection of couplings.
We will also frequently use the gluing lemma~\cite[Chapter 1, pp.~11--12]{Vil09}.

For $\mu,\nu\in \Pp(X)$, put
\begin{align*}
 F_\mu(\nu)&=W_p^p(\mu,\nu), &
 U_\mu(x)&=F_\mu(\delta_x)=\int d(x,z)^p\,d\mu(z),\\
 P(\mu,\nu)&=\int U_\mu\,d\nu, &
 G(\mu,\nu)&=P(\mu,\nu)-F_\mu(\nu).
\end{align*}
The restriction $U_\mu$ to the Dirac set is the Wasserstein potential used, for example, in \cite[Section~3.1]{GTV22}.

The kernel $G$ is symmetric and non-negative: it measures the gain obtained by optimizing over couplings rather than coupling independently. For $\mu,\nu,\rho\in\Pp(X)$, taking a convex combination
of optimal couplings between $\mu,\rho$ and $\nu,\rho$,
respectively, yields the pointwise inequality
\begin{equation}\label{eq:convex}
 F_{(1-s)\mu+s\nu}(\rho)\leq(1-s)F_\mu(\rho)+sF_\nu(\rho),
 \qquad 0\leq s\leq1.
\end{equation}
Thus, by symmetry, $(\mu,\nu) \mapsto F_\mu(\nu)$ is convex in each
of its two arguments separately. Equality in
\eqref{eq:convex} holds at every Dirac measure $\delta_x$,
since any coupling with a Dirac measure is unique.

It follows that $G$ is concave in each argument under convex combinations.

\par\medskip\noindent
\begin{minipage}[c]{0.58\textwidth}
\setlength{\parindent}{\normalparindent}By $c$-cyclical monotonicity of optimal transport plans
\cite[Theorem~5.10]{Vil09}, if $\pi$ is optimal, then for every pair $(x,y),(x^\prime,y^\prime)\in \supp \pi$,
\begin{equation}\label{eq:swap}
 d(x,y)^p+d(x',y')^p\leq d(x,y')^p+d(x',y)^p.
\end{equation}
A strict violation would allow a cost-decreasing exchange of equal amounts of mass near the two pairs.
\end{minipage}\hfill
\begin{minipage}[c]{0.38\textwidth}
    \centering
    \begin{tikzpicture}[scale=0.8,
        point/.style={circle, fill=black, inner sep=1.8pt},
        transport/.style={-{Stealth[length=2mm]}, thick},
        exchange/.style={-{Stealth[length=2mm]}, dashed}
    ]
        \node[point, label=below left:$x$] (x) at (0,0) {};
        \node[point, label=below right:$x'$] (xp) at (2.1,-0.4) {};
        \node[point, label=above:$y$] (y) at (1.1,2.4) {};
        \node[point, label=right:$y'$] (yp) at (3.1,1.45) {};

        \draw[exchange] (x) -- (yp);
        \draw[exchange] (xp) -- (y);

        \draw[transport] (x) -- (y);
        \draw[transport] (xp) -- (yp);
    \end{tikzpicture}
    
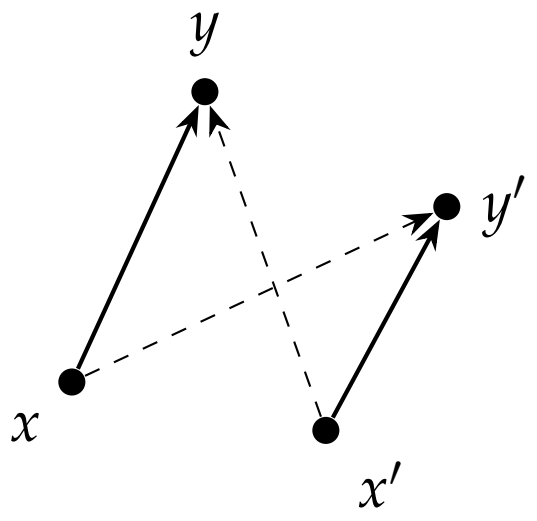
\captionof{figure}{Two-point $c$-cyclical monotonicity:
    exchanging the transport destinations cannot decrease
    the total cost.}
    \label{fig:cyclical-monotonicity}
\end{minipage}
\par\medskip

For an optimal product plan, \eqref{eq:swap} becomes an equality,
since the exchanged pairs also belong to its support.
 Accordingly, fixing the notation $h_{xx'}=d(x,\cdot)^p-d(x',\cdot)^p$, we see that
\begin{equation}\label{eq:orth}
 G(\mu,\nu)=0\quad\Longleftrightarrow\quad
 h_{xx'}\text{ is constant on }\supp\nu
 \text{ for all }x,x'\in\supp\mu.
\end{equation}
Indeed, the left-hand condition means precisely that $\mu\otimes\nu$ is
optimal, whereas the right-hand condition expresses equality in
\eqref{eq:swap} on $\supp\mu$ and $\supp\nu$. Integrating this
against $\pi\otimes\mu\otimes\nu$ for any $\pi\in\Pi(\mu,\nu)$
shows that all couplings share the cost of $\mu\otimes\nu$ and are
thus optimal.

We recall the equality case of the Wasserstein triangle
inequality (cf.\ the proof following \cite[Example~6.3]{Vil09}). If for some
$t\in(0,1)$,
\[
 W_p(\alpha,\eta)\leq tW_p(\alpha,\beta)
 \quad\text{and}\quad
 W_p(\eta,\beta)\leq(1-t)W_p(\alpha,\beta),
\]
the triangle inequality forces equality in both bounds.
We call $\eta$ a \emph{time-$t$ interpolant}.
For any gluing $\pi$ of optimal couplings along
$\alpha\to\eta\to\beta$, the equality cases of the triangle
inequality in $X$ and Minkowski's inequality for $p>1$ yield
\begin{equation}\label{eq:interpolation}
 d(x,y)=t\,d(x,z),\qquad
 d(y,z)=(1-t)d(x,z)
 \quad\text{for $\pi$-almost every }(x,y,z)\in X^3.
\end{equation}

\paragraph{Order theory.}
In Section~\ref{sec:pairs} we use the terminology of Davey and
Priestley~\cite{DP02}.

A partially ordered set $(L,\leq)$ is a \emph{lattice} if every pair
of elements has a greatest lower bound (its \emph{meet}) and a least
upper bound (its \emph{join}). It is \emph{complete} if every subset
has a meet and a join, including the empty set. A \emph{least element}
of $L$ is an element $0$ such that $0\leq x$ for every $x\in L$.
In a complete lattice, the least element is the join of the empty set.
In a lattice with least element $0$, an \emph{atom} is an element
$a>0$ with no element strictly between $0$ and $a$.

A \emph{closure operator} on a partially ordered set $(L,\leq)$ is an
order-preserving map $C:L\to L$ satisfying $x\leq C(x)$ and
$C(C(x))=C(x)$ for every $x\in L$. An element $y$ is \emph{closed}
if $C(y)=y$. For each $x\in L$, its closure $C(x)$ is the least
closed element above $x$. If $L$ is complete, the closed elements
form a complete lattice in the induced order.

In Section~\ref{sec:pairs}, we apply this construction to a power set
ordered by inclusion. For a closure operator $C$ on the power set of
$S$, the closed sets have intersections as meets, closures of unions
as joins, and $C(\varnothing)$ as their least element. Each point
$x\in S$ \emph{generates} the closed set $C(\{x\})$, the smallest
closed set containing $x$.

\section{Recognizing Dirac measures}\label{sec:dirac}

In this section, we are concerned with characterizing the Dirac
measures \emph{intrinsically} within the geometry of the
Wasserstein space $(\Pp(X),W_p)$.

For this purpose, given $\alpha,\beta\in\Pp(X)$, we will consider the set of measures whose
distance potentials minorize the arithmetic average
of the distance potentials $F_\alpha$ and $F_\beta$:
\[
 \mathcal J(\alpha,\beta)
 =\{\eta\in\Pp(X):2F_\eta\leq F_\alpha+F_\beta\}.
\]
By \eqref{eq:convex}, the linear midpoint $(\alpha+\beta)/2$
belongs to this set and we observe that $\mu$ is a Dirac measure if and only if for all $\alpha,\beta\in\Pp(X)$, the inequality is saturated at $\mu$, i.e.
\[
 F_{(\alpha+\beta)/2}(\mu)
 =\frac{F_\alpha(\mu)+F_\beta(\mu)}{2}.
\] Indeed, one direction follows from the
equality of \eqref{eq:convex} on Dirac measures, and for the other direction, we use that
if $\mu$ is not Dirac, we can write $\mu=(\alpha+\beta)/2$ for
distinct $\alpha,\beta\in\Pp(X)$ and so get
\[
 F_{(\alpha+\beta)/2}(\mu)=0
 <\frac{F_\alpha(\mu)+F_\beta(\mu)}{2}.
\]
Note that by symmetry of the Wasserstein metric, the above characterization
is equivalent to characterizing Dirac measures as precisely
those measures whose distance potentials are affine with
respect to the linear convex structure.

This characterization, however, is in terms of the linear convex and not the \emph{metric} structure of the Wasserstein space. To characterize Dirac measures metrically we reformulate the condition: rather than requiring equality for the linear midpoint (an object of the linear convex structure),
we ask that, for every $\alpha,\beta\in\Pp(X)$, there
exists a distance potential \emph{touching} the arithmetic average
of $F_\alpha$ and $F_\beta$ from below at $\mu$.
This leads to the following a priori weaker condition, which is formulated entirely in terms of the Wasserstein metric.

\par\medskip\noindent
\begin{minipage}[c]{0.56\textwidth}
\setlength{\parindent}{\normalparindent}\begin{definition}
A measure $\mu\in\Pp(X)$ is called \emph{Jensen saturated}
if, for every $\alpha,\beta\in\Pp(X)$, there exists
$\eta\in\mathcal J(\alpha,\beta)$ such that
\[
 2F_\eta(\mu)=F_\alpha(\mu)+F_\beta(\mu).
\]
\end{definition}

That is to say, we single out those measures at which every
arithmetic average of two distance potentials can be
touched from below by some distance potential.
\end{minipage}\hfill
\begin{minipage}[c]{0.40\textwidth}
    \centering
    \begin{tikzpicture}[scale=0.78]
        \draw[thick, domain=-2.5:2.5, samples=100]
            plot (\x,{1.2+0.34*\x*\x})
            node[right] {$\frac{F_\alpha+F_\beta}{2}$};

        \draw[thick, dashed, domain=-2.5:2.5, samples=100]
            plot (\x,{1.2+0.12*\x*\x})
            node[right] {$F_\eta$};

        \draw[dotted] (0,0.5) -- (0,1.2);
        \fill (0,1.2) circle (1.8pt);
        \node[below] at (0,0.5) {$\mu$};
    \end{tikzpicture}
    
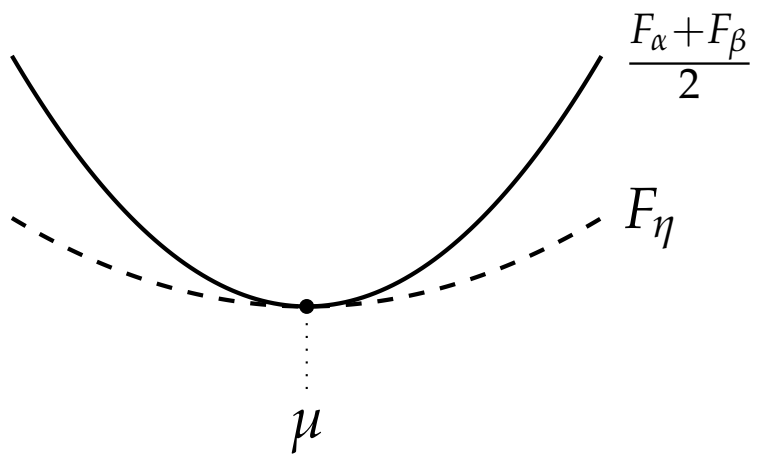
\captionof{figure}{Jensen saturation at $\mu$: every arithmetic
    average of two distance potentials can be touched
    from below by a distance potential at that measure.}
    \label{fig:jensen-saturation}
\end{minipage}
\par\medskip

The entire point of this section is to show that \emph{Jensen saturation} is actually not weaker after all, intertwining the linear convex and metric structures.

\begin{theorem}\label{thm:dirac}
If $X$ is geodesic, then $\mu\in\Pp(X)$ is a Dirac measure
if and only if it is Jensen saturated.
\end{theorem}

For the forward direction, take $\mu=\delta_x$ and
$\alpha,\beta\in\Pp(X)$. By \eqref{eq:convex}, the midpoint
$\eta=(\alpha+\beta)/2$ lies in $\mathcal J(\alpha,\beta)$ with
\[
 2F_\eta(\delta_x)=F_\alpha(\delta_x)+F_\beta(\delta_x),
\]
so $\delta_x$ is Jensen saturated. For the converse, we construct
a family of pairs $\alpha,\beta$ for which the elements of
$\mathcal J(\alpha,\beta)$ approximate the linear midpoint
$(\alpha+\beta)/2$. In a limiting transport problem, Jensen saturation
then forces the optimal cost to be affine along a particular direction
in the simplex of target masses. We show that this is impossible
once $\supp\mu$ contains two distinct points.

For the remainder of this section, we assume that $X$ is geodesic.

\subsection{A three-point configuration}

\begin{lemma}\label{lem:triangle}
If $\mu$ is Jensen saturated and $u,v\in\supp\mu$ are distinct, then there is some $w\notin\{u,v\}$ that satisfies
\begin{equation}\label{eq:triangle}
 d(u,w)^p+d(w,v)^p=d(u,v)^p.
\end{equation}
\end{lemma}

\begin{proof}
Throughout the proof, write $L:=d(u,v)>0$.
Since $\mu$ is Jensen saturated there exists $\eta \in \mathcal J(\delta_u, \delta_v)$ such that \[F_\eta(\mu)=\frac{F_{\delta_u}(\mu)+F_{\delta_v}(\mu)}{2}.\]
By definition of $\mathcal J(\delta_u, \delta_v)$, $F_\eta \leq \frac{F_{\delta_u}+F_{\delta_v}}{2}$. Evaluating at the Dirac measure $\delta_x$, we find

\begin{equation}\label{eq:dom}U_\eta(x)=F_\eta(\delta_x) \leq \frac{F_{\delta_u}(\delta_x)+F_{\delta_v}(\delta_x)}{2}=\frac{d(u,x)^p+d(v,x)^p}{2},\qquad \text{ for all }x\in X.\end{equation}
Integrating \eqref{eq:dom} against $\mu$ and applying the definition of $\eta$, we obtain
\[
\begin{aligned}
 F_\eta(\mu)
 &\leq P(\eta,\mu)
 =\int_X U_\eta\,d\mu\\
 &\leq\frac12\int_X \bigl(d(u,x)^p+d(v,x)^p\bigr)\,d\mu(x)\\
 &=\frac{F_{\delta_u}(\mu)+F_{\delta_v}(\mu)}{2}
 =F_\eta(\mu).
\end{aligned}
\]
Here, for the first inequality, we used that $\eta\otimes\mu$
is an admissible coupling of $\eta$ and $\mu$, whence its
transport cost $P(\eta,\mu)$ is at least the optimal
transport cost $F_\eta(\mu)=W_p^p(\eta,\mu)$.

Consequently, all inequalities are equalities. In particular, $G(\eta,\mu)=0$, and by continuity, equality holds in \eqref{eq:dom} on $\supp\mu$.

By \eqref{eq:orth} and symmetry of $G$, the function $h_{uv}(y)=d(u,y)^p-d(v,y)^p$ is constant on $\supp\eta$. Equality in \eqref{eq:dom} at $u$ and $v$ yields $U_\eta(u)=U_\eta(v)=L^p/2$, so
\[
 \int_X h_{uv}\,d\eta=U_\eta(u)-U_\eta(v)=0.
\]
Hence $h_{uv}=0$ on $\supp\eta$; from which we deduce that $d(u,y)=d(v,y)$ for all $y\in\supp\eta$. Since $\int_X d(u,y)^p\,d\eta(y)=U_\eta(u)=L^p/2$ and $\eta$ is a probability measure, there exists some $z\in\supp\eta$ on which the integrand is at least the average, i.e. $d(u,z)^p\geq L^p/2$. Or expressed differently,
\[
 d(u,z)=d(v,z)=:R\geq\frac{L}{2^{1/p}}.
\]
Let $c$ be a midpoint of $u,v$, so that $d(u,c)=d(c,v)=L/2$.
By \eqref{eq:dom}, we directly have
\[
 W_p(\delta_c,\eta)\leq \frac L2,\qquad
 W_p(\eta,\delta_z)\leq R.
\]
Assume $d(c,z)=L/2+R$. The Wasserstein triangle inequality yields
\[
 \frac L2+R=W_p(\delta_c,\delta_z)
 \leq W_p(\delta_c,\eta)+W_p(\eta,\delta_z)
 \leq \frac L2+R,
\]
which forces $W_p(\delta_c,\eta)=L/2$ and $W_p(\eta,\delta_z)=R$.
Thus $\eta$ is a time-$t_0$ interpolant between
$\delta_c$ and $\delta_z$, where $t_0:=L/(L+2R)$. The optimal couplings of
$(\delta_c,\eta)$ and $(\eta,\delta_z)$ are given uniquely by
$\delta_c\otimes\eta$ and $\eta\otimes\delta_z$, respectively. Thus
the glued measure in \eqref{eq:interpolation} from the
preliminaries is necessarily
$\pi=\delta_c\otimes\eta\otimes\delta_z$. Accordingly,
\[
 d(y,z)=(1-t_0)\,d(c,z)
 =\frac{2R}{L+2R}\left(\frac L2+R\right)=R,
\]
for $\eta$-almost every $y\in X$, and hence for every
$y\in\supp\eta$ by continuity. Evaluating at
$y=z\in\supp\eta$ gives $R=0$, contradicting
$R\geq L/2^{1/p}>0$.

\par\medskip\noindent
\begin{minipage}[c]{0.54\textwidth}
\setlength{\parindent}{\normalparindent}Thus $d(c,z)<L/2+R$. Consequently, no geodesic from $c$ to $z$
passes through $u$ or $v$: a geodesic through $u$, say, would
give $d(c,z)=d(c,u)+d(u,z)=L/2+R$, and likewise for $v$.
Finally consider the continuous function
$f(\cdot)=d(u,\cdot)^p+d(v,\cdot)^p$. Since $c$ is a midpoint
of $u,v$ and $p>1$, we have
$f(c)=2^{1-p}L^p<L^p$, whereas by choice of $z$,
$f(z)=2R^p\geq L^p$.
By the intermediate value theorem along a geodesic from
$c$ to $z$, $f$ attains $L^p=d(u,v)^p$ at some point $w\neq u,v$
on this geodesic.\qedhere
\end{minipage}\hfill
\begin{minipage}[c]{0.42\textwidth}
    \centering
    \begin{tikzpicture}[
        point/.style={circle,fill=black,inner sep=1.6pt}
    ]
        \coordinate (u) at (-2.4,0);
        \coordinate (v) at (2.4,0);
        \coordinate (c) at (0,0);
        \coordinate (z) at (0,2.8);

        \draw[dashed] (u) -- node[above left] {$R$} (z);
        \draw[dashed] (v) -- node[above right] {$R$} (z);

        \draw[thick] (u) -- node[above] {$L/2$} (c)
                         -- node[above] {$L/2$} (v);

        \draw[thick] (c)
            .. controls (0.5,0.9) and (0.5,1.9) ..
            (z) coordinate[pos=0.5] (w);

        \node[point,label=below:$u$] at (u) {};
        \node[point,label=below:$v$] at (v) {};
        \node[point,label=below:$c$] at (c) {};
        \node[point,label=above:$z$] at (z) {};
        \node[point,label=right:$w$] at (w) {};
    \end{tikzpicture}
    
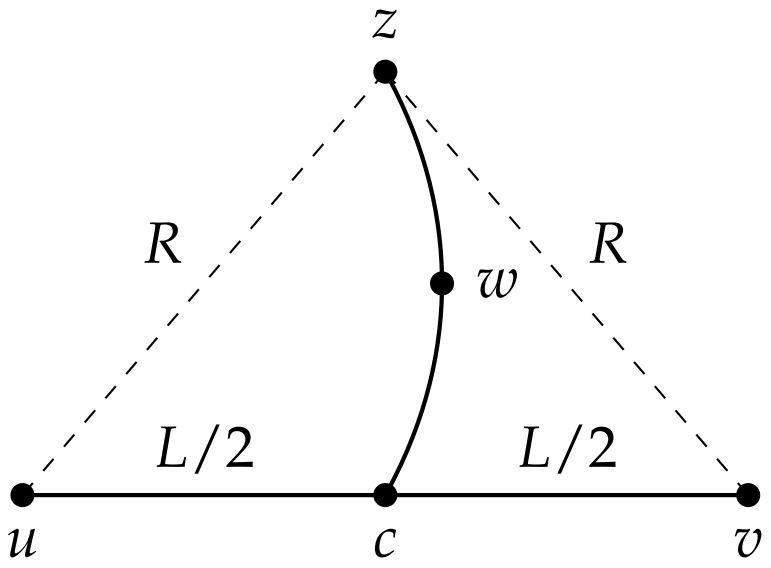
\captionof{figure}{With $L=d(u,v)$: since $d(c,z)<L/2+R$, a geodesic from $c$ to $z$
    avoids $u$ and $v$. Along this geodesic there is a point
    $w$ satisfying $d(u,w)^p+d(w,v)^p=d(u,v)^p$.}
    \label{fig:three-point-configuration}
\end{minipage}
\end{proof}

\subsection{Recovering linear midpoints on a transport rectangle}

Next, with Lemma~\ref{lem:rectangle}, we show how to recover some linear midpoints from the
Wasserstein metric. The recovery is exact when $X$ is uniquely
geodesic but only approximate in general.

Fix distinct $u,v,w\in X$ satisfying \eqref{eq:triangle} and write
$A=d(u,w)$, $B=d(w,v)$ and $L=d(u,v)$. For $a,b\in[0,1]$, put
\[
 \alpha=a\delta_u+(1-a)\delta_w,\qquad
 \beta=b\delta_v+(1-b)\delta_w.
\]
Choose $t>0$ with $4tL<A$. For each of the four assignments
$x\to z$, let $m_j$ be the mass a given coupling of $\alpha$ and
$\beta$ sends from $x$ to $z$, and $E_j$ the set of all time-$t$
points $y$ between $x$ and $z$, i.e.\ those satisfying $
 d(x,y)=t\,d(x,z)$ and $d(y,z)=(1-t)d(x,z)$.

We index the sets and masses by starting point and destination as follows.
\[
 \begin{array}{c|cc}
     &v&w\\ \hline
   u&E_1&E_2\\
   w&E_3&E_4
 \end{array}
 \qquad
 m=\begin{pmatrix}m_1&m_2\\m_3&m_4\end{pmatrix}
 \in\Delta_3,\qquad
 \Delta_3=\left\{m\in[0,1]^4:\sum_{j=1}^4m_j=1\right\}.
\]
The row and column sums of $m$ give the weights of $\alpha$ and
$\beta$, respectively. Since $L^p=A^p+B^p$, the cost of the coupling is
$
 m_1L^p+m_2A^p+m_3B^p
 =(m_1+m_2)A^p+(m_1+m_3)B^p
 =aA^p+bB^p=:D^p.$
Thus \emph{every} coupling of $\alpha$ and $\beta$ is optimal.

Before we state Lemma~\ref{lem:rectangle} under general assumptions, we restrict for a moment to the case that $X$ is uniquely geodesic, in which case each $E_j$ contains exactly one point.
The couplings of $\alpha$ and $\beta$ then correspond bijectively
to their time-$t$ interpolants. For any two such interpolants
$\lambda^0,\lambda^1$, Lemma~\ref{lem:rectangle} recovers their midpoint intrinsically. Indeed, it gives
\begin{equation}\label{eq:rectangle-exact}
 \mathcal J(\lambda^0,\lambda^1)
 =\left\{\frac{\lambda^0+\lambda^1}{2}\right\}.
\end{equation}

In general, the mass $m_j$ may pass through several points of $E_j$.
Now, for each $n$, we choose one point $x_{j,n}$ in each $E_j$ and set
$\lambda_{m,n}:=\sum_{j=1}^4 m_j\delta_{x_{j,n}}$ for all $m\in\Delta_3$.
In the first row we realize the transfer cost asymptotically by requiring
\[
 d(x_{1,n},x_{2,n})^p\longrightarrow
 k_1:=\inf_{x\in E_1,\,y\in E_2}d(x,y)^p.
\]
We use this sequence since without properness, the infimum need not be attained. In the second row every pair has distance $tB$, so
we simply fix $x_{3,n}=x_3\in E_3$ and $x_{4,n}=w$.

\begin{lemma}\label{lem:rectangle}
Let $m^0,m^1\in\Delta_3$ have the same row and column sums and set
$\bar m=(m^0+m^1)/2$. For every sequence $(\eta_n)$ in $\Pp(X)$,
\[
 \eta_n\in\mathcal J(\lambda_{m^0,n},\lambda_{m^1,n})
 \ \text{for all }n
 \quad\Longrightarrow\quad
 W_p(\eta_n,\lambda_{\bar m,n})\longrightarrow0.
\]
\end{lemma}

\begin{proof}
Take $a,b$ to be the common first row and first column sums of
$m^0,m^1$, respectively, and set $\alpha=a\delta_u+(1-a)\delta_w$ and $\beta=b\delta_v+(1-b)\delta_w$ as before. Thus both matrices $m^0$ and $m^1$ represent couplings
of $\alpha$ and $\beta$. We write $\lambda_n^i=\lambda_{m^i,n}$
for $i=0,1$. Since the map $m\mapsto\lambda_{m,n}$ is affine,
$\lambda_{\bar m,n}=(\lambda_n^0+\lambda_n^1)/2$.

We test the defining inequality of $\mathcal J$ at four measures.
The tests at $\alpha$ and $\beta$ will show that $\eta_n$ is a time-$t$
interpolant. Those at $\lambda_n^0$ and $\lambda_n^1$ control both
the component masses and the cost of moving the mass in each
$E_j$ to the chosen point $x_{j,n}$.

\medskip\noindent\emph{The time-$t$ interpolants.}
We claim that $\rho\in\Pp(X)$ is a time-$t$ interpolant between
$\alpha$ and $\beta$ if and only if its component masses
\[
 m(\rho):=\begin{pmatrix}
 \rho(E_1)&\rho(E_2)\\
 \rho(E_3)&\rho(E_4)
 \end{pmatrix}
\]
form the mass matrix of a coupling between $\alpha$ and $\beta$.

First observe that the four sets are pairwise disjoint.
Indeed, the rows $R_1=E_1\cup E_2$ and $R_2=E_3\cup E_4$ lie in
the closed balls of radius $tL$ about $u$ and $w$, respectively.
Since $4tL<A$,
\begin{equation}\label{eq:row-separation}
 \operatorname{diam}R_r\leq 2tL\quad(r=1,2),\qquad
 d(x,y)\geq A-2tL>2tL\quad(x\in R_1,\ y\in R_2).
\end{equation}
Within the first row the distances to $u$ are $tL$ and $tA$,
so the reverse triangle inequality gives $k_1\geq t^p(L-A)^p>0$.
In the second row $E_3$ and $E_4=\{w\}$ are separated by $tB$.

Now let $\rho$ be an interpolant and glue optimal couplings along
$\alpha\to\rho\to\beta$. By \eqref{eq:interpolation}, for almost
every triple $(x,y,z)$ the point $y$ lies in the component for
$x\to z$. Since the components are disjoint, $y\in E_1$ if and
only if $(x,z)=(u,v)$, and similarly for the other three entries.
Hence $m(\rho)$ is the mass matrix of the $(1,3)$-marginal,
which couples $\alpha$ and $\beta$.

Conversely, if $m(\rho)$ represents a coupling of $\alpha$ and
$\beta$, its entries sum to one, so the four components carry all
of $\rho$. Coupling each point to the starting point of its row
and, separately, to the destination of its column gives
$
 W_p^p(\alpha,\rho)\leq t^p D^p$ and $
 W_p^p(\rho,\beta)\leq (1-t)^p D^p.
$

Indeed, each distance in the original coupling is scaled by $t$
and $1-t$, respectively. The triangle inequality forces equality
in both bounds.

In particular,  we see that $\lambda_n^0$ and $\lambda_n^1$ are interpolants
since by definition $m(\lambda_n^i)=m^i$.
Testing the defining inequality of $\mathcal J$ at $\alpha$ and
$\beta$ gives the same two bounds for $\eta_n$. Thus $\eta_n$ is
also an interpolant, and $m(\eta_n)$ has the same row and column
sums as $m^0,m^1$.

\medskip\noindent\emph{Recovering the component masses.}
Two matrices with the same row and column sums differ by a
multiple of $e=\left(\begin{smallmatrix}1&-1\\-1&1\end{smallmatrix}\right)$. Thus $m^0$, $m^1$ and $m(\eta_n)$ all lie on the affine line
$\bar m+\mathbb R e$.
After interchanging $m^0,m^1$ if necessary, we can therefore write
\begin{equation}\label{eq:rectangle-masses}
 m^0=\bar m-\varepsilon e,\qquad m(\eta_n)=\bar m+s_ne,\qquad m^1=\bar m+\varepsilon e
\end{equation}
for some $\varepsilon\geq0$ and $s_n\in\R$. Thus $|s_n|$ is the error in
each of the four component masses.

\par\medskip\noindent
\begin{minipage}[c]{0.59\textwidth}
Every optimal coupling between two interpolants $\rho,\sigma$
preserves the rows. Indeed, their row masses agree, so a transfer
between rows would force an equal transfer in the opposite direction.
By \eqref{eq:row-separation}, exchanging the destinations of two
such assignments in the support would shorten both transport
distances (Figure~\ref{fig:row-exchange}), contrary to
cyclical monotonicity~\eqref{eq:swap}.
\end{minipage}\hfill
\begin{minipage}[c]{0.39\textwidth}
 \centering
 \begin{tikzpicture}[
   every node/.style={font=\small},
   point/.style={circle,fill=black,inner sep=1.6pt},
   cluster/.style={gray,densely dashed,rounded corners=5pt},
   transport/.style={-{Stealth[length=2mm]},thick},
   exchange/.style={-{Stealth[length=2mm]},dashed}
 ]
   \node at (0,2.38) {$\rho$};
   \node at (2.35,2.38) {$\sigma$};
   \draw[cluster] (-1.88,1.30) rectangle (2.85,2.00);
   \draw[cluster] (-1.88,-0.35) rectangle (2.85,0.35);
   \node at (-1.02,1.65) {$E_1\cup E_2$};
   \node at (-1.02,0) {$E_3\cup E_4$};
   \node[point] (s1) at (0,1.65) {};
   \node[point] (s2) at (0,0) {};
   \node[point] (t1) at (2.35,1.65) {};
   \node[point] (t2) at (2.35,0) {};
   \draw[transport] (s1) -- (t2);
   \draw[transport] (s2) -- (t1);
   \draw[exchange] (s1) -- (t1);
   \draw[exchange] (s2) -- (t2);
 \end{tikzpicture}
 
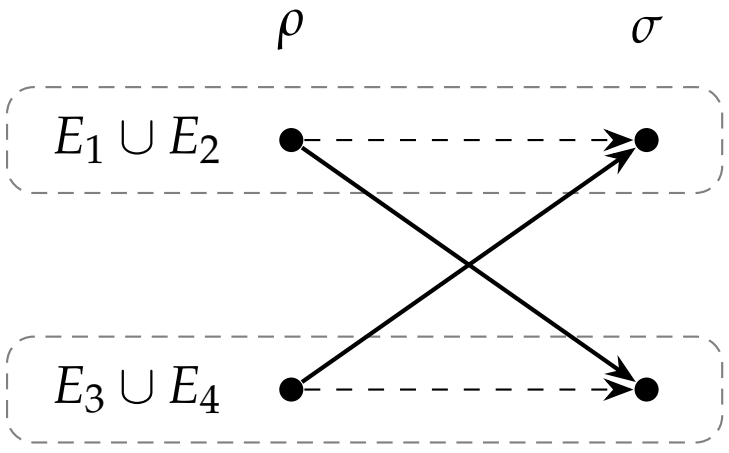
\captionof{figure}{Both transport distances exceed $2tL$ (solid
 arrows). After exchanging destinations, both are at most $2tL$
 (dashed arrows).}
 \label{fig:row-exchange}
\end{minipage}
\par\medskip

If $m(\rho)-m(\sigma)=s e$, at least $|s|$ units of mass must
therefore cross between the two components of \emph{each} row.
Each crossing costs at least $k_1$ per unit in the first row
and exactly $k_2$ in the second, where we recall that
\[
 k_1=\inf_{x\in E_1,\,y\in E_2}d(x,y)^p,\qquad
 k_2:=\inf_{x\in E_3,\,y\in E_4}d(x,y)^p=(tB)^p.
\]
Put
\[
 K:=k_1+k_2,\qquad K_n:=d(x_{1,n},x_{2,n})^p+k_2\longrightarrow K.
\]
Recall that $\lambda_{m(\rho),n}$ and $\lambda_{m(\sigma),n}$
place the mass of each $E_j$ at $x_{j,n}$, $j=1,2,3,4$.
For $s\geq0$, we pass from the former to the latter by moving
$s$ units of mass from $x_{1,n}$ to $x_{2,n}$ and $s$ from
$x_{4,n}$ to $x_{3,n}$, leaving all other mass in place.
For $s<0$, we reverse both transfers. By the argument above
(Figure~\ref{fig:row-exchange}), this is optimal since we move
only the required $|s|$ units in each row, now at the fixed
unit costs $d(x_{1,n},x_{2,n})^p$ and $k_2$, respectively. Thus
\begin{equation}\label{eq:rectangle-distance}
 W_p^p(\rho,\sigma)\geq K|s|,\qquad
 W_p^p(\lambda_{m(\rho),n},\lambda_{m(\sigma),n})=K_n|s|.
\end{equation}

Since $m^1-m^0=2\varepsilon e$, testing the defining inequality of
$\mathcal J$ at $\lambda_n^0$ and $\lambda_n^1$ gives, by
\eqref{eq:rectangle-distance},
\begin{equation}\label{eq:rectangle-tests}
 W_p^p(\eta_n,\lambda_n^i)
 \leq\tfrac12 W_p^p(\lambda_n^0,\lambda_n^1)
 =K_n\varepsilon,\qquad i=0,1.
\end{equation}
By subtracting the expressions in \eqref{eq:rectangle-masses}, we also have
\[
 m(\eta_n)-m^0=(s_n+\varepsilon)e,\qquad m(\eta_n)-m^1=(s_n-\varepsilon)e,
\]
so \eqref{eq:rectangle-distance} gives the lower bounds
$K|s_n+\varepsilon|$ and $K|s_n-\varepsilon|$ for $i=0$ and $i=1$, respectively.
Taking the larger yields
\[
 K(\varepsilon+|s_n|)\leq K_n\varepsilon,\qquad\text{so}\qquad
 |s_n|\leq\frac{K_n-K}{K}\,\varepsilon\longrightarrow0.
\]
It follows from \eqref{eq:rectangle-masses} that $m(\eta_n)\to\bar m$
component-wise.

This alone does not imply $W_p(\eta_n,\lambda_{\bar m,n})\to0$,
since we have yet to control how $\eta_n$ distributes its mass
within each $E_j$. To isolate the effect of the discrepancies in
the component masses, we send each $y\in E_j$ to $Q_n(y):=x_{j,n}$ and put
\[
 \widehat\eta_n:=(Q_n)_\#\eta_n
 =\sum_{j=1}^4\eta_n(E_j)\,\delta_{x_{j,n}}=\lambda_{m(\eta_n),n}.
\]
Both $\widehat\eta_n$ and $\lambda_{\bar m,n}$ are supported on
$\{x_{1,n},x_{2,n},x_{3,n},x_{4,n}\}$, so \eqref{eq:rectangle-distance} gives
\[
 W_p^p(\widehat\eta_n,\lambda_{\bar m,n})=K_n|s_n|\longrightarrow0.
\]

\medskip\noindent\emph{Moving the mass to the points $x_{j,n}$.}
It remains to show that the cost of $Q_n$ tends to zero, so that
\[
 W_p(\eta_n,\widehat\eta_n)
 =W_p\bigl(\eta_n,(Q_n)_\#\eta_n\bigr)\longrightarrow0.
\]
For this we use the two bounds in \eqref{eq:rectangle-tests}
together. Glue optimal couplings along
$\lambda_n^0\to\eta_n\to\lambda_n^1$ to obtain a measure $\pi_n$
on triples $(x,y,z)$. The two legs (the $(1,2)$- and $(2,3)$-marginals
of $\pi_n$) cost at most $2K_n\varepsilon$ in total.
We shall see that the crossings between components account for
at least $2K\varepsilon$, leaving at most $2\varepsilon(K_n-K)$ to control the cost of $Q_n$.

Since both couplings preserve rows, $x,y,z$ lie in a common row
$R_r$ for $\pi_n$-almost every triple.

\par\medskip\noindent
\begin{minipage}[c]{0.57\textwidth}
If $x\ne z$, then $x$ and $z$ are the two points chosen in this row,
so one of them is $Q_n(y)$. One leg joins $y$ to $Q_n(y)$ and the
other crosses between components (Figure~\ref{fig:rectangle-legs}).
Hence
\[
 d(x,y)^p+d(y,z)^p\geq k_r+d(y,Q_n(y))^p.
\]
\end{minipage}\hfill
\begin{minipage}[c]{0.40\textwidth}
 \centering
 \begin{tikzpicture}[
   every node/.style={font=\small},
   point/.style={circle,fill=black,inner sep=1.6pt},
   cluster/.style={gray,densely dashed,rounded corners=5pt},
   transport/.style={-{Stealth[length=2mm]},thick}
 ]
   \draw[cluster] (-0.53,-0.75) rectangle (2.50,0.55);
   \draw[cluster] (3.48,-0.75) rectangle (4.72,0.55);
   \node[fill=white,inner sep=2pt] at (0.985,0.55) {$E_1$};
   \node[fill=white,inner sep=2pt] at (4.10,0.55) {$E_2$};
   \node[point,label=below:$x$] (x) at (0,0) {};
   \node[point,label=below:$y$] (y) at (1.90,0) {};
   \node[point,label=below:$z$] (z) at (4.10,0) {};
   \draw[transport] (x) -- (y);
   \draw[transport] (y) -- (z);
 \end{tikzpicture}
 
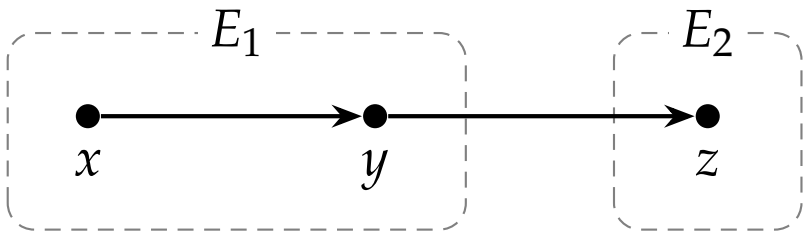
\captionof{figure}{Here $x=Q_n(y)=x_{1,n}$. The first leg costs
 $d(y,Q_n(y))^p$ and the second costs at least $k_1$.}
 \label{fig:rectangle-legs}
\end{minipage}
\par\medskip\noindent
If $x=z$, either $x=z=Q_n(y)$ or both legs cross between components
and each costs at least $k_r$. In the latter case we use
$d(y,Q_n(y))\leq 2tL$ from \eqref{eq:row-separation}.
Thus, with $\kappa=\min\{k_1,k_2\}/(2tL)^p\in(0,1]$, we have in all cases
\[
 d(x,y)^p+d(y,z)^p
 \geq k_r\,\mathbf 1_{\{x\ne z\}}+\kappa\,d(y,Q_n(y))^p.
\]

The $(1,3)$-marginal couples $\lambda_n^0$ and $\lambda_n^1$
within rows. Since $m^1-m^0=2\varepsilon e$, it gives mass at least $2\varepsilon$
to pairs with $x\ne z$ in each row. Integrating gives
\[
 2K\varepsilon+\kappa\int d(y,Q_n(y))^p\,d\eta_n(y)
 \leq W_p^p(\lambda_n^0,\eta_n)+W_p^p(\eta_n,\lambda_n^1)
 \leq 2K_n\varepsilon.
\]
Consequently,
\[
 W_p^p(\eta_n,\widehat\eta_n)\leq\int d(y,Q_n(y))^p\,d\eta_n(y)
 \leq\frac{2\varepsilon}{\kappa}(K_n-K)\longrightarrow0.
\]
The triangle inequality now gives
\[
 W_p(\eta_n,\lambda_{\bar m,n})
 \leq W_p(\eta_n,\widehat\eta_n)+W_p(\widehat\eta_n,\lambda_{\bar m,n})
 \longrightarrow0. \qedhere
\]
\end{proof}

\begin{remark}
If $k_1$ is attained, we may use the same minimizing pair
for all $n$. For the resulting interpolants $\lambda^0,\lambda^1$,
Lemma~\ref{lem:rectangle} applied to the constant sequence
$\eta_n=\eta$ shows that every
$\eta\in\mathcal J(\lambda^0,\lambda^1)$ equals their linear
midpoint. The midpoint itself belongs to this set by
\eqref{eq:convex}. Properness guarantees attainment since
$E_1$ and $E_2$ are then compact.

If $X$ is uniquely geodesic, each $E_j$ contains exactly
one point. Indeed, the two geodesic segments through any
time-$t$ point concatenate to the unique geodesic for
that assignment. Consequently, every interpolant $\rho$
is uniquely determined by its mass matrix $m(\rho)$,
and \eqref{eq:rectangle-exact} holds for \emph{every}
pair of time-$t$ interpolants between $\alpha$ and $\beta$,
even without assuming properness.
\end{remark}

\subsection{A convex-geometric obstruction}\label{subsec:obstruction}

We will now prove the converse of Theorem~\ref{thm:dirac} by contradiction.
Suppose that a Jensen saturated measure $\mu$ has two distinct
points $u,v$ in its support. Using the four sequences
$(x_{i,n})_{n\in\N}$, $i=1,2,3,4$, introduced in preparation
for Lemma~\ref{lem:rectangle}, we construct a \emph{limiting transport
problem} and examine how its optimal cost depends on the masses
assigned to the four targets.

As before, consider any two mass matrices with the same row and column sums.
We shall use Lemma~\ref{lem:rectangle} to show that, in this
limiting transport problem, Jensen saturation forces the optimal
cost at their midpoint to \emph{equal} the average of the two endpoint
costs. Yet, as we shall deduce from Lemma~\ref{lem:allocation}, the positions of \(u\) and \(v\) will yield strict inequality in \eqref{eq:convex} at least at one such midpoint.

Before carrying out this argument, we prove the
mentioned auxiliary Lemma~\ref{lem:allocation}. For
its formulation, recall that any two mass matrices with the same
row and column sums differ by a multiple of $e=(1,-1,-1,1)$.
Since moving along $e$ changes the mass at \emph{every} target,
it will suffice to single out \emph{one} target in the sense
made precise below.

\begin{lemma}\label{lem:allocation}
Let $Y$ be a Polish metric space, $\rho\in\Pp(Y)$, and
$S=\{y_1,\ldots,y_k\}\subseteq Y$ a set of $k\geq2$ distinct points.
If, for some $u,v\in\supp\rho$, the function
\[
 h_{uv}(y)=d(u,y)^p-d(v,y)^p
\]
has a unique minimum on $S$ at $y_j$, then some full-support
$\lambda\in\mathscr P(S)$ satisfies
\[
 F_\rho(\lambda)<\frac{F_\rho(\lambda^0)+F_\rho(\lambda^1)}2
\]
for all $\lambda^0,\lambda^1\in\mathscr P(S)$ with linear midpoint
$\lambda$ that assign different masses to $y_j$.
\end{lemma}

\begin{proof}
\setlength{\abovedisplayskip}{7pt plus 2pt minus 2pt}
\setlength{\belowdisplayskip}{7pt plus 2pt minus 2pt}
By \eqref{eq:convex} and symmetry of the Wasserstein metric,
$F_\rho$ is convex on the simplex $\mathscr P(S)$. In what follows we reduce the claim to finding an affine function $\ell:\mathscr P(S)\to\R$
with
$\ell(\sigma)\leq F_\rho(\sigma)$ for every $\sigma\in\mathscr P(S)$ and which is such that its contact set
\[
 \mathcal C_\ell
 :=\{\sigma\in\mathscr P(S):F_\rho(\sigma)=\ell(\sigma)\}
\]
has the following two properties: it contains a measure $\lambda$ of full support on $S$ (here meaning that $\lambda(\{y_i\})>0$ for all $i=1,\dots, k$); and it is such that every measure in $\mathcal C_\ell$ assigns the same mass to $y_j$ as $\lambda$, i.e. \[\sigma\in\mathcal C_\ell
  \quad\Longrightarrow\quad
  \sigma(\{y_j\})=\lambda(\{y_j\}). \]
 The remaining mass may be distributed differently among the
 other targets.

To see why this suffices, suppose we have found such a bound and let
$\lambda^0,\lambda^1\in\mathscr P(S)$ with
\[
 \lambda=\frac{\lambda^0+\lambda^1}{2},
 \qquad \lambda^0(\{y_j\})\ne\lambda^1(\{y_j\}).
\]
Then, since $\lambda(\{y_j\})$ is the average of these two distinct
masses, it lies strictly between them and so neither $\lambda^0$
nor $\lambda^1$ belongs to $\mathcal C_\ell$. Consequently,
\[
\begin{aligned}
 F_\rho(\lambda)
 &=\ell(\lambda)=\frac{\ell(\lambda^0)+\ell(\lambda^1)}{2}<\frac{F_\rho(\lambda^0)+F_\rho(\lambda^1)}{2}.
\end{aligned}
\]

\medskip\noindent\emph{\textbf{Interlude on Kantorovich duality for finitely many targets.}} It therefore only remains to construct such a bound. To motivate what follows, we recall Kantorovich duality as specialized to this setting. Fix $\sigma=\sum_i m_i\delta_{y_i}$
and write $c_i(z)=d(z,y_i)^p$. The original transport problem
consists in transporting $\rho$ at minimum cost subject to
the constraint that exactly $m_i$ units of mass must arrive
at each $y_i$. To each of these constraints we associate a
\emph{dual variable} $\psi_i\in\R$, which we may think of as
the \emph{price} paid per unit delivered to $y_i$, irrespective
of its origin.

\par\medskip\noindent
\begin{minipage}[c]{0.54\textwidth}
\setlength{\parindent}{\normalparindent}\noindent
Transport from $z$ to $y_i$ thus yields a profit of
\mbox{$\psi_i-c_i(z)$} per unit (Figure~\ref{fig:transport-prices}).
If we were free to choose the destination, the greatest profit
per unit at $z$ would be
\[
 M_\psi(z):=\max_i\bigl(\psi_i-c_i(z)\bigr).
\]
Every plan in $\Pi(\rho,\sigma)$ earns the same total payment
$\sum_i m_i\psi_i$, while its total profit is at most
$\int_Y M_\psi\,d\rho$. Subtracting profit from payment gives the following affine
lower bound on $\mathscr P(S)$
\[
 F_\rho(\sigma)\geq
 \ell_\psi(\sigma):=\sum_i m_i\psi_i-\int_Y M_\psi\,d\rho.
\]
\end{minipage}\hfill
\begin{minipage}[c]{0.43\textwidth}
 \centering
 \begin{tikzpicture}[
   every node/.style={font=\small},
   point/.style={circle,fill=black,inner sep=1.6pt},
   route/.style={-{Stealth[length=2mm]},semithick,shorten >=1.4pt}
 ]
   \draw[fill=black!5,draw=black!65,thin]
     (-0.89,0.12)
     .. controls (-0.80,0.68) and (-0.21,0.77) .. (0.25,0.69)
     .. controls (0.69,0.61) and (1.19,0.31) .. (1.12,-0.22)
     .. controls (1.05,-0.79) and (0.51,-0.90) .. (0.09,-0.74)
     .. controls (-0.34,-0.58) and (-0.99,-0.50) .. cycle;
   \node[point] (z) at (0,0) {};
   \node[above=1pt,xshift=3pt] at (z) {$z$};
   \node at (0.76,-0.08) {$\rho$};
   \node[point] (y1) at (-0.97, 1.72) {};
   \node[point] (y2) at ( 2.72, 0.87) {};
   \node[point] (y3) at (-1.94,-1.54) {};
   \node[point] (y4) at ( 1.96,-1.08) {};
   \foreach \i/\side/\price/\offset in
     {1/left/below/-8pt,2/right/below/0pt,3/left/above/-2pt,4/right/above/5pt}{
     \draw[route] (z) -- (y\i);
     \node[\side=1pt] at (y\i) {$y_{\i}$};
     \node[\price=2pt,xshift=\offset] at (y\i) {$\psi_{\i}$};
   }
   \node at (-0.04, 1.16) {$c_1(z)$};
   \node at ( 1.58, 0.97) {$c_2(z)$};
   \node at (-0.77,-1.17) {$c_3(z)$};
   \node at ( 0.94,-1.14) {$c_4(z)$};
 \end{tikzpicture}
 
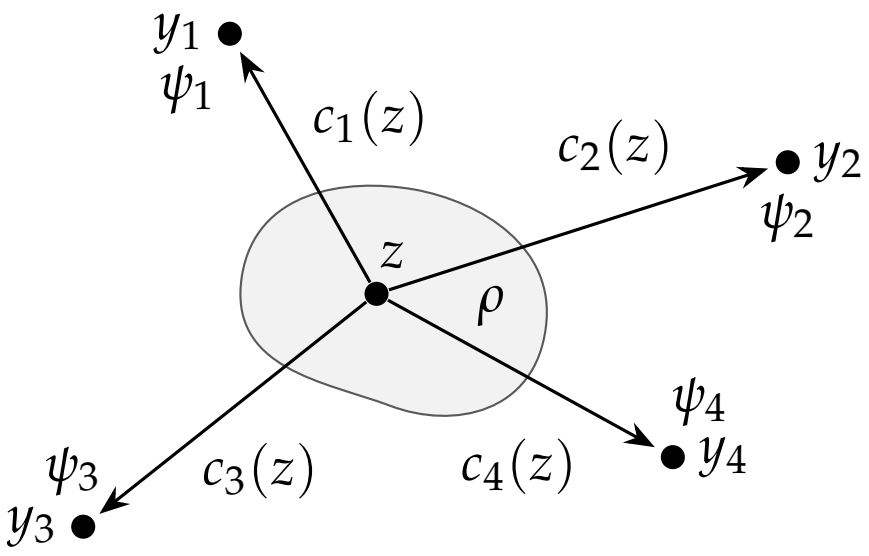
\captionof{figure}{Four possible destinations for mass at $z$.
 Each arrow carries a cost $c_i(z)$ and each destination $y_i$
 offers a price $\psi_i$ per unit.}
 \label{fig:transport-prices}
\end{minipage}
\par\medskip\noindent
Integrating $c_i(z)\geq\psi_i-M_\psi(z)$ against any $\pi\in\Pi(\rho,\sigma)$ gives
the same lower bound, with equality precisely when
$\pi$ uses only maximizing targets, i.e.
\begin{equation}\label{eq:maximizing-targets}
 \int_{Y\times S}d(z,y)^p\,d\pi(z,y)=\ell_\psi(\sigma)
 \Longleftrightarrow
 \psi_i-c_i(z)=M_\psi(z)
 \;\text{for $\pi$-a.e. }(z,y_i)\in Y\times S.
\end{equation}

\emph{Kantorovich duality} \cite[Theorem~5.10(iii)]{Vil09} asserts that,
for \emph{prescribed positive target masses}, we can always choose
prices so that equality holds, i.e.\ $F_\rho(\sigma)=\ell_\psi(\sigma)$.
Indeed, since $\max_i c_i\in L^1(\rho)$, we have
\[
 F_\rho(\sigma)=\max_{\varphi,\psi}
 \left(\sum_i m_i\psi_i-\int_Y\varphi\,d\rho\right),
\]
where the maximum is taken over source potentials
$\varphi\in L^1(\rho)$ and target prices $\psi\in\R^k$ satisfying
$\psi_i-\varphi(z)\leq c_i(z)$ for every $z\in Y$ and every $i$.
For fixed prices, these constraints simply require that
$\varphi\geq M_\psi$. Thus, optimizing first over the source
potential, we obtain
\[
 F_\rho(\sigma)=\max_{\psi\in\R^k}\ell_\psi(\sigma).
\]

We now reverse the question. For \emph{fixed prices} $\psi$,
which target measures can we obtain by transporting mass from
$\rho$ only to profit-maximizing targets?

By \eqref{eq:maximizing-targets} and the existence of optimal
transport plans, these are precisely the measures belonging to
the contact set $\mathcal C_{\ell_\psi}$. The only freedom lies
in how we distribute mass at points where several targets offer
the same maximal profit.

\medskip\noindent\emph{Choosing the prices.}
By hypothesis, $c_j(u)-c_i(u)<c_j(v)-c_i(v)$ for every
$i\ne j$. Thus, by continuity, we can choose neighbourhoods $U,V$ of $u,v$
of positive $\rho$-mass such that
\[
 \sup_U(c_j-c_i)<\inf_V(c_j-c_i)\qquad(i\ne j).
\]

We shall use the mass of $V$ to reach all targets except $y_j$
and reserve the mass of $U$ for $y_j$. The point of the inequality
above is that even after fixing all the other prices, we shall
have an open interval of choices for $\psi_j$.

\begin{enumerate}[(i)]
	\item Set $y_j$ aside. Normalizing the mass on $V$ gives
the probability measure
\[
 \rho_V(A):=\frac{\rho(A\cap V)}{\rho(V)}
 \qquad(A\subseteq Y\text{ Borel}).
\]
By duality we can now choose prices $\psi_i$, $i\ne j$, so that a plan
using only maximizing targets transports $\rho_V$ to the uniform
measure on $S\setminus\{y_j\}$. Multiplying this plan by $\rho(V)$
restores the original mass on $V$ and gives each remaining target
mass $\rho(V)/(k-1)$.
\item
We want $y_j$ to be the unique maximizer on $U$ while preserving
the plan on $V$. At $z$, the difference between the profit at
$y_j$ and the greatest profit among the remaining targets is
$\psi_j-T(z)$, where
\[
 T(z):=c_j(z)+\max_{i\ne j}\bigl(\psi_i-c_i(z)\bigr)
      =\max_{i\ne j}\bigl(\psi_i+c_j(z)-c_i(z)\bigr).
\]
Adding $\psi_i$ to $c_j-c_i$ preserves the strict separation
between $U$ and $V$. Taking the maximum over the finitely many
$i\ne j$ thus gives $\sup_U T<\inf_V T$. We may therefore require
\[
 \sup_U T<\psi_j<\inf_V T.
\]
The first inequality makes $y_j$ the unique maximizer on $U$.
The second ensures that $y_j$ never maximizes on $V$, so the plan
from (i) still uses only maximizing targets.
\item We still have to control ties outside $U\cup V$. Since $y_j$ ties
for the maximum precisely where $T(z)=\psi_j$, it suffices to
choose $\psi_j$ in the above interval with $\rho\{T=\psi_j\}=0$.
This is always possible since $T_\#\rho$ has at most countably many atoms.
\item Send all the mass of $U$ to $y_j$, keep the plan on $V$ and
elsewhere choose the least maximizing index. The resulting plan
uses only maximizing targets, so by the above its target measure $\lambda$
belongs to $\mathcal C_{\ell_\psi}$. It clearly also has full support since
$y_j$ receives $\rho(U)>0$ from $U$ and each other target
receives $\rho(V)/(k-1)>0$ from $V$.

Finally, $y_j$ is the unique maximizer precisely on $\{T<\psi_j\}$.
Since ties involving $y_j$ have zero $\rho$-mass by (iii), we obtain by our above discussion that indeed
\[
 \sigma(\{y_j\})=\rho\{T<\psi_j\}=\lambda(\{y_j\})
 \qquad(\sigma\in\mathcal C_{\ell_\psi}).
\]
Thus $\ell_\psi$ has both properties required, and the assertion follows as described.\qedhere
\end{enumerate}
\end{proof}

\begin{proof}[Proof of Theorem~\ref{thm:dirac}]
As observed above, every Dirac measure is Jensen saturated,
since equality in \eqref{eq:convex} holds at Dirac measures
and we may therefore take $\eta=(\alpha+\beta)/2$.

For the converse direction, suppose that $\mu$ is Jensen saturated and that there exist distinct $u,v\in\supp\mu$, i.e. that $\mu$ is not a Dirac measure. Choose $w\notin\{u,v\}$ as in Lemma~\ref{lem:triangle} and consider the
transport rectangle from the preceding subsection. Since $B<L$,
we may choose $t>0$ with
\[
 4tL<A\qquad\text{and}\qquad B<(1-t)L.
\]

To obtain a contradiction, we wish to combine
Lemmas~\ref{lem:rectangle} and~\ref{lem:allocation} to establish
both equality and strict inequality in \eqref{eq:convex}
at the same midpoint.

One might therefore try to apply Lemma~\ref{lem:allocation}
directly to the four targets $x_{i,n}$ for each $n$.
However, Jensen saturation together with
Lemma~\ref{lem:rectangle} only yields asymptotic equality,
which is perfectly compatible with strict inequality
for every $n$.

We shall therefore first pass to a \emph{limiting transport
problem}, in which Jensen saturation forces exact equality,
and only then apply Lemma~\ref{lem:allocation}.

\medskip
To pass to this problem, perhaps the most natural approach would
be to pass to a common subsequence along which all four
sequences $(x_{i,n})_{n\in\N}$, $i=1,2,3,4$, converge.
However, while the last two are constant, the first two need not even
admit such a subsequence, as $X$ is not assumed to be proper.
Indeed, any such subsequence would yield a pair attaining $k_1$.

The crucial observation is now that the targets
$x_{i,n}$ enter the transport problem only through their
distance functions $d(\cdot,x_{i,n})$. These always converge
\emph{pointwise} along a common subsequence. Indeed, they
are $1$-Lipschitz and pointwise bounded, so the assertion
follows by a diagonal argument on a countable dense subset
of $X$.

We pause here to remark that the extraction of this
common subsequence is an instance of Karlsson's metric
analogue of the Banach--Alaoglu theorem
\cite[Proposition~6]{Kar21HB}. Indeed, with $u$ as base
point, the normalizing constants $d(u,x_{i,n})$ are
$tL$, $tA$, $d(u,x_3)$ and $A$, respectively, and hence
independent of $n$. Thus passing to pointwise limits of
the distance functions amounts to passing to pointwise
limits of the normalized distance functions
\[
 d(\cdot,x_{i,n})-d(u,x_{i,n}),
\]
whose limits are \emph{metric functionals} on $X$ in the
sense of Karlsson.

\medskip\noindent\emph{The limiting transport problem.}
We pass to this common subsequence without relabelling.
We now realize the four limiting distance functions as distances
to fixed targets in an enlarged metric space $\widehat X$. Put $\xi_3=x_3$
and $\xi_4=w$. For the two moving targets, adjoin $\xi_1,\xi_2$ to
$X$, retain $d$ on $X$ and set
\[
 \widehat d(z,\xi_i)=\lim_n d(z,x_{i,n})\quad(z\in X,\ i=1,2),
 \qquad \widehat d(\xi_1,\xi_2)=k_1^{1/p}.
\]
Since $d(x_{1,n},x_{2,n})\to k_1^{1/p}$, all triangle inequalities
pass to the limit. After identifying points at zero distance,
$\widehat X$ contains $X$ isometrically and is Polish, as we have
added at most two points. The four targets are distinct by
\eqref{eq:row-separation}, $k_1>0$ and $d(x_3,w)=tB>0$.

For $\rho\in\Pp(X)$ and $m\in\Delta_3$, put
\[
 \widehat\lambda_m:=\sum_{i=1}^4m_i\delta_{\xi_i},
 \qquad f_\rho(m):=W_{p,\widehat X}^p(\rho,\widehat\lambda_m).
\]
Relabelling each $x_{i,n}$ as $\xi_i$ gives a bijection between
the transport plans from $\rho$ to $\lambda_{m,n}$ and those
from $\rho$ to $\widehat\lambda_m$. The cost per unit sent from
$z$ to the $i$-th target changes from $d(z,x_{i,n})^p$ to
$c_i(z):=\widehat d(z,\xi_i)^p$. Comparing the costs of
corresponding plans gives
\begin{equation}\label{eq:cost-limit}
 \sup_{m\in\Delta_3}\bigl|W_p^p(\rho,\lambda_{m,n})-f_\rho(m)\bigr|
 \leq\int_X\max_{1\leq i\leq4}
 \bigl|d(z,x_{i,n})^p-c_i(z)\bigr|\,d\rho(z)\longrightarrow0.
\end{equation}
Here we used dominated convergence, since the integrand is bounded
by $(d(z,u)+A+tL)^p$. Thus \emph{pointwise} convergence of the
distance functions on $X$ yields \emph{uniform} convergence of the
optimal costs on $\Delta_3$.

\medskip

Let now $m^0,m^1\in\Delta_3$ differ by a multiple of $e$ and write
$\bar m=(m^0+m^1)/2$.  By Jensen saturation, there exists
$\eta_n\in\mathcal J(\lambda_{m^0,n},\lambda_{m^1,n})$ with
\begin{equation}\label{eq:sat}
 F_\mu(\eta_n)=
 \frac{F_\mu(\lambda_{m^0,n})+F_\mu(\lambda_{m^1,n})}2.
\end{equation}
By Lemma~\ref{lem:rectangle} and \eqref{eq:cost-limit},
\[
 W_p(\eta_n,\lambda_{\bar m,n})\longrightarrow0,\qquad
 W_p(\mu,\lambda_{\bar m,n})\longrightarrow f_\mu(\bar m)^{1/p}.
\]
The triangle inequality therefore gives
$W_p(\mu,\eta_n)\to f_\mu(\bar m)^{1/p}$ as well. Passing to the
limit in \eqref{eq:sat} gives
\begin{equation}\label{eq:affine}
 f_\mu(\bar m)=\frac{f_\mu(m^0)+f_\mu(m^1)}2.
\end{equation}
Since $m\mapsto\widehat\lambda_m$ is affine, $f_\mu$ is convex
by \eqref{eq:convex}. Thus \eqref{eq:affine} makes $f_\mu$ affine
on every segment parallel to $e$.

\medskip\noindent\emph{Where equality fails.}
Among the four targets $\xi_2$ is both the closest to $u$ and the
farthest from $v$. Indeed, recalling that $4tL<A$ and $B<(1-t)L$,
we have for $i=3,4$
\[
\begin{aligned}
 \widehat d(u,\xi_2)&=tA<tL=\widehat d(u,\xi_1)
       < A-tL\leq\widehat d(u,\xi_i),\\
 \widehat d(v,\xi_2)&\geq L-tA>(1-t)L=\widehat d(v,\xi_1)
       > B\geq\widehat d(v,\xi_i).
\end{aligned}
\]
Thus $h_{uv}$ has a unique minimum at $\xi_2$. Applying
Lemma~\ref{lem:allocation} in $\widehat X$ with source $\mu$ gives
a midpoint $\widehat\lambda_{\bar m}$ with all $\bar m_i>0$.
For sufficiently small $\varepsilon>0$ we may therefore take
\[
 m^0=\bar m-\varepsilon e,\qquad m^1=\bar m+\varepsilon e
\]
in $\Delta_3$. Finally, since $e_2=-1\neq 0$, the corresponding measures assign
different masses to $\xi_2$, and the lemma therefore gives
\[
 f_\mu(\bar m)<\frac{f_\mu(m^0)+f_\mu(m^1)}2,
\]
contradicting \eqref{eq:affine}. This finishes the proof, showing that $\mu$ is indeed a Dirac measure.
\end{proof}

\section{Recognizing two-point measures}\label{sec:pairs}

As in Section~\ref{sec:dirac}, we assume that $X$ is geodesic.
Let $Y$ be a second geodesic Polish space and let
$\Phi:\Pp(X)\to\Pp(Y)$ be an isometry. Since Jensen saturation is
defined in terms of the Wasserstein metric alone,
Theorem~\ref{thm:dirac}, applied to both spaces, shows that $\Phi$
maps $\D(X)$ onto $\D(Y)$.
Restricting $\Phi$ to this set, we recover an isometry $f:X\to Y$
such that $\Phi(\delta_x)=\delta_{f(x)}$;
the self-isometry $\Psi=(f_\#)^{-1}\circ\Phi$ of $\Pp(X)$ then fixes
the Dirac measures \emph{pointwise}. As a consequence,
the map $\mu\mapsto U_\mu(x)=W_p^p(\mu,\delta_x)$ is invariant under
$\Psi$ for every $x\in X$.
Fubini then yields
\[
 P(\Psi\mu,\Psi\nu)
 =\int U_\mu\,d(\Psi\nu)
 =\int U_{\Psi\nu}\,d\mu
 =\int U_\nu\,d\mu
 =P(\mu,\nu).
\]
Since the push-forward $f_\#:\Pp(X)\to\Pp(Y)$ preserves both
independent and optimal transport costs (i.e.\ preserves $P$ and $W_p$),
the same holds for our original isometry $\Phi=f_\#\circ\Psi$.
Thus the kernel $G(\mu,\nu)=P(\mu,\nu)-F_\mu(\nu)$ is intrinsic
to the Wasserstein metric: every isometry between Wasserstein
spaces over geodesic Polish spaces preserves $G$.

We now turn to the structure given by $G$, which is strictly weaker
than the Wasserstein metric whenever $X$ has at least two points.
Indeed, since $G(\delta_x,\cdot)\equiv 0$ for every $x\in X$, we may
arbitrarily permute the Dirac measures while fixing all other measures
without changing $G$. By density of the non-Dirac measures, no
non-trivial such permutation is an isometry.

Thus, while $G$ cannot distinguish individual Dirac measures, it
determines their set, since $G(\mu,\mu)=P(\mu,\mu)$ vanishes precisely
on $\D(X)$. We shall see that $G$ alone also suffices to recover
$A_2(X)$.

\subsection{Atoms of the polar lattice}\label{subsec:orthogonality}

We begin by asking what can already be recovered from the relation
$G(\mu,\nu)=0$ alone. We shall see that this relation gives rise to
a polar lattice of extreme subsets of $\Pp(X)$. Every two-point
measure generates an atom of this lattice, and every atom admits
a two-point generator. However, measures with larger support may
also generate the same atom.

We then turn to the information contained in the non-zero values
of $G$. In Section~\ref{subsec:counting}, we show that, given a suitable
parametrized linear segment joining two Dirac measures, we can use
$G$ to recover the weights of the two-point generators of a fixed
atom. Finally, in Section~\ref{subsec:generators}, we show how $G$
alone distinguishes the two-point generators of each atom from its
other generators.

\medskip

For a subset $\mathcal E\subseteq\Pp(X)$, we define its
\emph{polar} as
\[
 \mathcal E^\perp
 =\{\sigma\in\Pp(X):G(\sigma,\eta)=0
                      \text{ for every }\eta\in\mathcal E\}.
\]
In words, $\sigma\in\mathcal E^\perp$ if and only if the coupling $\sigma\otimes\eta$
is optimal for every $\eta\in\mathcal E$.  We write $\mu^\perp$
for $\{\mu\}^\perp$.
The set $\mathcal E^\perp$ is an \emph{extreme subset} with respect to the linear convex structure
of $\Pp(X)$. Indeed, if $(1-t)\sigma+t\tau\in\mathcal E^\perp$
for $0<t<1$, then $\sigma,\tau\in\mathcal E^\perp$ by concavity
and non-negativity of $G$.

The map $\mathcal E\mapsto\mathcal E^\perp$ is the \emph{polarity}
induced by the symmetric relation $G=0$
\cite[Chapter~IV, \S5]{Bir48}. It reverses inclusion, and symmetry
gives $\mathcal E\subseteq\mathcal E^{\perp\perp}$.
Thus it is an \emph{order-reversing quasi-involution}.
Applying the inclusion to $\mathcal E^\perp$ gives
$\mathcal E^\perp\subseteq\mathcal E^{\perp\perp\perp}$,
while taking polars in the original inclusion gives the reverse, so $\mathcal E^\perp=\mathcal E^{\perp\perp\perp}$.
Hence the \emph{double polar} $\mathcal E\mapsto\mathcal E^{\perp\perp}$
is a closure operator whose closed sets are precisely the polars.
The sets $\mathcal E=\mathcal E^{\perp\perp}$, ordered by inclusion, form a complete lattice,
which we call the \emph{polar lattice}. Its least element is
\[
 \varnothing^{\perp\perp}=\Pp(X)^\perp=\D(X).
\]

Every closed set strictly containing $\D(X)$ contains some
$\sigma\notin\D(X)$ and hence also $\sigma^{\perp\perp}$.
Therefore the atoms are precisely the minimal elements of
$\{\sigma^{\perp\perp}:\sigma\notin\D(X)\}$. In particular,
every non-Dirac measure in an atom generates it.

For arbitrary $\mu,\sigma\in\Pp(X)$ we have
\begin{equation}\label{eq:double-polar}
 \sigma\in\mu^{\perp\perp}
 \quad\Longleftrightarrow\quad \mu^\perp\subseteq\sigma^\perp
 \quad\Longleftrightarrow\quad \sigma^{\perp\perp}\subseteq\mu^{\perp\perp}.
\end{equation}
The first equivalence follows from the symmetry of $G$, the second
from order reversal and the triple-polar identity.
Hence a non-Dirac measure $\mu$ generates an atom precisely when
$\mu^\perp$ is maximal among the polars of non-Dirac measures,~i.e.
\begin{equation}\label{eq:atom}
 \mu^\perp\subseteq\sigma^\perp\quad\Longrightarrow\quad
 \mu^\perp=\sigma^\perp
 \qquad(\sigma\notin\D(X)).
\end{equation}

Record that every atom has a two-point generator. Indeed, let $\mu$
generate an atom $A$ and take distinct $a,b\in\supp\mu$. For
$\tau=\tfrac12(\delta_a+\delta_b)$ we have
$\mu^\perp\subseteq\tau^\perp$ by \eqref{eq:orth}. Equality follows
from \eqref{eq:atom}, so $\tau^{\perp\perp}=A$.

Suppose that $\supp\mu=\{a,b\}$ with $a\ne b$.
Since $h_{aa}=h_{bb}=0$ and $h_{ba}=-h_{ab}$,
the only condition in \eqref{eq:orth} is that $h_{ab}$
is constant on $\supp\eta$. Thus $\mu^\perp$ consists
precisely of the measures supported on a level set of $h_{ab}$.
In a real Hilbert space at $p=2$, these level sets are hyperplanes
orthogonal to $b-a$. Recall that $G$ then vanishes precisely on pairs
of measures supported on affine subspaces orthogonal to each other
(see~\cite[Lemma~6.2]{Klo10} and~\cite[Lemma~3.15]{GTV22}).
Thus $\mu^{\perp\perp}$ consists of the measures supported on lines
parallel to $b-a$. Each non-Dirac member has polar $\mu^\perp$
since its support spans such a line. Thus $\mu$ generates an atom
and $h_{ab}$ \emph{orders} the support of each of its members.
We show that both conclusions persist in general.

\begin{lemma}\label{lem:orthogonal}
Let $\mu$ be a two-point measure with $\supp\mu=\{a,b\}$.
For every $\sigma\in\mu^{\perp\perp}$,
$h_{ab}$ is injective on $\supp\sigma$.
If $u,v\in\supp\sigma$ satisfy $h_{ab}(u)<h_{ab}(v)$,
then $h_{uv}$ is a strictly increasing function of $h_{ab}$
on all of $X$.
In particular, every two-point measure generates an atom.
\end{lemma}

\par\medskip\noindent
\begin{minipage}{\linewidth}
\begin{minipage}[c]{0.59\linewidth}
 \centering
 \begin{tikzpicture}[
   every node/.style={font=\small,inner sep=2pt},
   point/.style={circle,fill=black,inner sep=1.65pt},
   level/.style={black!60,thin,dash pattern=on 3pt off 2.4pt},
   ordered/.style={-{Stealth[length=2.2mm]},semithick}
 ]
   \coordinate (u) at (0,0);
   \coordinate (v) at (3.60,0);
   \coordinate (z) at (6,2.25);
   \coordinate (a) at (0.95,-1);
   \coordinate (b) at (5.00,-1);

   \foreach \x/\valueH in {0/{h_{ab}(u)},3.60/{h_{ab}(v)},6/{c}}{
     \draw[level] (\x,-1.37) -- (\x,2.75)
       node[above=1pt,black] {$h_{ab}=\valueH\vphantom{(v)}$};
   }
   \draw[ordered] (-0.65,0) node[left] {$\sigma$} -- (6.65,0);
   \draw[ordered] (-0.65,-1) node[left] {$\mu$} -- (6.65,-1);
   \node[point,label=below:$a$] at (a) {};
   \node[point,label=below:$b$] at (b) {};
   \node[point,label=below right:$u$] at (u) {};
   \node[point,label=below right:$v$] at (v) {};

   \draw[thick] (u) -- node[pos=.34,above=2pt] {$\gamma$}
              coordinate[pos=.60] (w) (z);
   \node[point,label={[xshift=1pt]right:$z$}] at (z) {};
   \node[circle,draw,thick,fill=white,inner sep=1.65pt,
         label=above left:$w$] at (w) {};
 \end{tikzpicture}
\end{minipage}\hfill
\begin{minipage}[c]{0.385\linewidth}
 
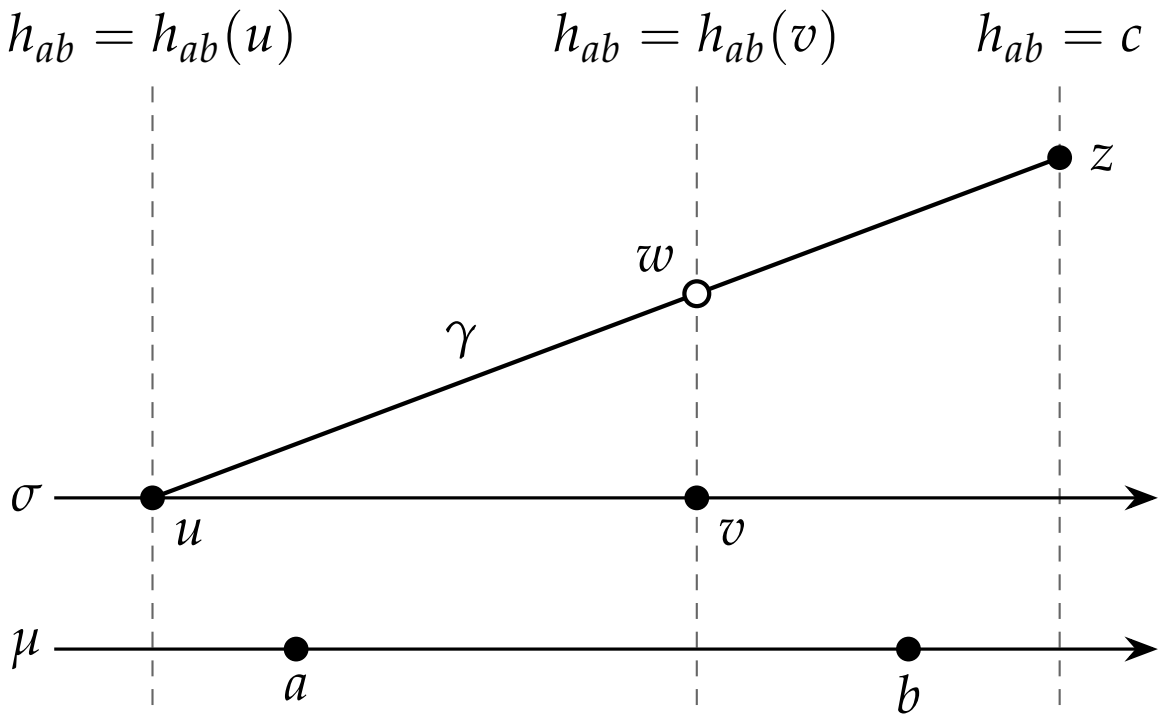
\captionof{figure}{In the Euclidean plane with $p=2$, $h_{ab}$
 and $h_{uv}$ increase along the arrows and have the same level
 sets (dashed). The geodesic $\gamma$ from $u$ to $z$ reaches the
 level of $v$ at $w$. Hence $h_{uv}(w)=h_{uv}(v)>0$, so
 $d(v,w)<d(u,w)$.}
 \label{fig:polar-order}
\end{minipage}
\end{minipage}
\par\medskip

\begin{proof}
Clearly, $h_{ab}(x)=h_{ab}(y)$ is equivalent to $h_{xy}(a)=h_{xy}(b)$. By \eqref{eq:orth}, this is in turn equivalent to
\[G(\tfrac12(\delta_x+\delta_y),\mu)=G(\tfrac12(\delta_x+\delta_y),\tfrac12(\delta_a+\delta_b))=0,\]
meaning that $\tfrac12(\delta_x+\delta_y)\in \mu^\perp$. Consequently, if $\mu^\perp\subseteq\sigma^\perp$, applying \eqref{eq:orth} once more yields $h_{uv}(x)=h_{uv}(y)$ for $u,v\in\supp\sigma$. In other words, $h_{uv}$ is constant on the level sets of $h_{ab}$ and we conclude that there exists $\varphi:\R \to \R$ with
$h_{uv}=\varphi\circ h_{ab}$ on $X$.
Since $h_{uv}(u)<0<h_{uv}(v)$ for $u\ne v$, we necessarily
have $h_{ab}(u)\ne h_{ab}(v)$. Thus $h_{ab}$ is injective
on $\supp\sigma$.

To prove that $\mu$ generates an atom, we want to show that $h_{ab}$ and
$h_{uv}$ have the same level sets. We already know that $h_{uv}$
is constant on each level set of $h_{ab}$. The converse will
follow from the strict monotonicity of $\varphi$.

Order the pair so that $h_{ab}(u)<h_{ab}(v)$.
Along a geodesic from $u$ to $v$, $h_{uv}$ increases strictly.
Hence $h_{ab}$ is injective there and, by continuity and the
ordering of its endpoints, strictly increasing. Thus $\varphi$
is strictly increasing on $[h_{ab}(u),h_{ab}(v)]$.

For $c\in h_{ab}(X)$ above $h_{ab}(v)$, follow a unit-speed geodesic $\gamma$
from $u$ to a point $z$ of level $c$ (Figure~\ref{fig:polar-order}).
At the first point $w=\gamma(t_0)$ with $h_{ab}(w)=h_{ab}(v)$, we have
$h_{uv}(w)=h_{uv}(v)=d(u,v)^p>0$. Set $r(t)=t-d(v,\gamma(t))$.
Then $r(t_0)=d(u,w)-d(v,w)>0$. For $s<t$, the triangle inequality
gives $d(v,\gamma(t))\le d(v,\gamma(s))+t-s$, so $r(s)\le r(t)$; in other words $r$ is non-decreasing.

Set $F(t,r)=t^p-(t-r)^p$ for $0\le r\le t$.
For fixed $r>0$, as $p>1$, $F$ increases strictly with $t$.
It also increases with $r$ for fixed $t$. Thus for $t_0\le s<t$,
we have $0<r(s)\le r(t)$ and so
\[
 h_{uv}(\gamma(s))=F(s,r(s))<F(t,r(s))\le F(t,r(t))=h_{uv}(\gamma(t)).
\]
As before, it follows that $\varphi$ is strictly increasing on
$[h_{ab}(v),c]$. Interchanging
$u,v$ and replacing $h_{ab}$ by $h_{ba}=-h_{ab}$ treats the lower levels.

If $\sigma$ is non-Dirac, choose one such pair $u,v$. Every
$\eta\in\sigma^\perp$ is supported on a level set of $h_{uv}$,
hence on a level set of $h_{ab}$. This gives the reverse inclusion
$\sigma^\perp\subseteq\mu^\perp$. Thus $\sigma^\perp=\mu^\perp$,
and \eqref{eq:atom} shows that $\mu$ generates an atom.
\end{proof}

Fix an atom $A$ and a two-point generator with support $\{a,b\}$.
We close this subsection by recording two interesting consequences of this lemma: 

\begin{enumerate}[(i)]
\Needspace{5\baselineskip}
\item \label{obs:atom-preorder} \textbf{Atoms induce total preorders on $X$.}
Write $x\le y$ if $h_{ab}(x)\le h_{ab}(y)$ and $x<y$ if
$h_{ab}(x)<h_{ab}(y)$. This gives a total preorder on $X$.
By Lemma~\ref{lem:orthogonal} it restricts to a total order on
the support of each $\rho\in A$.
Now take distinct $u,v\in\supp\rho$, ordered so that $u<v$.
By Lemma~\ref{lem:orthogonal}, $h_{uv}$ is a strictly increasing
function of $h_{ab}$ on $X$. Thus replacing $(a,b)$ by $(u,v)$
gives the same preorder on all of $X$. In particular, this applies
when $\rho$ is any other two-point generator of $A$. Reversing the
order of its support points replaces $h_{uv}$ by $h_{vu}=-h_{uv}$.
Hence $A$ determines the preorder up to reversal.

\item\label{obs:atom-embedding} \textbf{Supports embed isometrically into a line.}
Fix $\rho\in A$ and put $S=\supp\rho$. For
$z_1<z_2<z_3$ in $S$, choose $y$ on a geodesic from $z_1$ to $z_3$
with $h_{ab}(y)=h_{ab}(z_2)$. Since $h_{z_i z_2}$ is constant on each level
set of $h_{ab}$, we obtain
\[
 d(z_i,y)^p=d(z_i,z_2)^p+d(z_2,y)^p,\qquad i=1,3.
\]
If $y\ne z_2$, then $z_2$ is strictly closer than $y$ to both
endpoints, contradicting the triangle inequality. Hence $y=z_2$
and distances add in the order given by $h_{ab}$. Fixing $z_0\in S$,
we obtain the order-preserving isometric embedding
$z\mapsto\operatorname{sgn}(h_{ab}(z)-h_{ab}(z_0))\,d(z,z_0)$.
\end{enumerate}

The zeros of $G$ alone need not distinguish the two-point generators
of $A$. For instance, on $\R$ every non-Dirac measure generates
$\Pp(\R)$ since $h_{ab}$ is injective whenever $a\ne b$.

\subsection{Ordered couplings and weights}\label{subsec:counting}

We call a coupling \emph{ordered} if, for any $(u,x),(v,y)$ in its
support, $u<v$ implies $x\le y$.

\begin{lemma}\label{lem:ordered-couplings}
A measure $\rho\in\Pp(X)$ belongs to $A$ if and only if every
ordered coupling of $\rho$ with any $\xi\in\Pp(X)$ is optimal.
In this case every optimal coupling is ordered.
\end{lemma}
\begin{proof}
Let $\tau=\tfrac12(\delta_a+\delta_b)$. If every ordered coupling
of $\rho$ is optimal, this applies to $\rho\otimes\xi$ whenever
$\xi\in\tau^\perp$, since all points of $\supp\xi$ are tied.
Thus $\tau^\perp\subseteq\rho^\perp$ and $\rho\in A$.

Now suppose $\rho\in A$. For an optimal coupling and two support pairs
$(u,x),(v,y)$ with $u<v$,
\eqref{eq:swap} gives $h_{uv}(x)\le h_{uv}(y)$, hence $x\le y$.

For the converse, take finitely many pairs in the support of an ordered
coupling. List them in increasing order of their sources, ordering
the targets of each repeated source in the same way. Then both lists
are non-decreasing. After any permutation of the targets we can
restore the original assignment by exchanging adjacent inverted
indices. For $u<v$ and $x\le y$, replacing the crossed pairs $(u,y),(v,x)$
by $(u,x),(v,y)$ saves $h_{uv}(y)-h_{uv}(x)\ge0$ by
Lemma~\ref{lem:orthogonal}. If the sources coincide, the exchange leaves
the cost unchanged. This proves $d^p$-cyclical
monotonicity and hence optimality by \cite[Theorem~5.10(ii)]{Vil09}.
\end{proof}

We now turn to the question of how to distinguish the two-point
generators of $A$ from its other generators. To motivate what follows, suppose for a moment
that we are already given a linear segment joining two Dirac measures
\[
 B_t(x,y)=(1-t)\delta_x+t\delta_y,\qquad 0\leq t\leq1,
\]
with $x<y$. We shall see that, for any generator $\rho$ of $A$,
the function $
 t\longmapsto G(\rho,B_t(x,y))$ 
determines whether $\rho$ is a two-point measure and, if so, its weights.

For $B_q(u,v)\in A$ with $u<v$ and $0<q<1$, and for any $x\le y$,
\begin{equation}\label{eq:triangle-profile}
 G(B_q(u,v),B_t(x,y))
 =\big(h_{uv}(y)-h_{uv}(x)\big)\big(\min\{q,t\}-qt\big).
\end{equation}
Indeed, suppose first that $x\ne y$. Writing $r$ for the mass
transported from $v$ to $y$, every coupling of $B_q(u,v)$ and
$B_t(x,y)$ is of the form
\[
 \begin{array}{c|cc|c}
   & x & y & \\ \hline
 u & 1-q-t+r & t-r & 1-q \\
 v & q-r & r & q \\ \hline
   & 1-t & t & 1
 \end{array}
 \qquad \max\{0,q+t-1\}\leq r\leq\min\{q,t\}.
\]
Increasing $r$ shifts mass from the off-diagonal entries of the
coupling matrix to its diagonal entries. By Lemma~\ref{lem:orthogonal},
the resulting saving per unit increase in $r$ is non-negative, indeed:
\[
 \begin{aligned}
 &d(u,y)^p+d(v,x)^p-d(u,x)^p-d(v,y)^p\\
 &\qquad=h_{uv}(y)-h_{uv}(x)\geq0.
 \end{aligned}
\]

Thus $r=\min\{q,t\}$ gives an optimal coupling, whereas the
independent coupling corresponds to $r=qt$. This proves
\eqref{eq:triangle-profile}. For $x=y$ both sides vanish.

\par\medskip\noindent
\begin{minipage}[c]{0.60\textwidth}
\setlength{\parindent}{\normalparindent}Suppose now that $x<y$ and put
$C=h_{uv}(y)-h_{uv}(x)>0$. Then \eqref{eq:triangle-profile} becomes
\[
 G(B_q(u,v),B_t(x,y))=C
 \begin{cases}
  (1-q)t,&0\leq t\leq q,\\
  q(1-t),&q\leq t\leq1.
 \end{cases}
\]
The graph is a triangle whose vertex lies at $t=q$
(Figure~\ref{fig:triangle-profile}) and this is precisely the
parameter at which the mass available at $v$ equals the mass
required at $y$.
\end{minipage}\hfill
\begin{minipage}[c]{0.375\textwidth}
 \centering
 \begin{tikzpicture}[
    x=4cm,y=1.7cm,
    every node/.style={font=\small}
 ]
    \coordinate (P) at (0.36,1);
    \draw[-{Stealth[length=2mm]}]
        (-0.06,0) -- (1.12,0) node[right] {$t$};
    \draw[-{Stealth[length=2mm]}]
        (0,-0.08) -- (0,1.35);
    \draw[densely dashed,black!55] (0.36,0) -- (P);
    \draw[thick] (0,0) -- (P) -- (1,0);
    \fill (P) circle (1.6pt) node[above=3pt] {$Cq(1-q)$};
    \node[below=2pt] at (0,0) {$0$};
    \node[below=2pt] at (0.36,0) {$q$};
    \node[below=2pt] at (1,0) {$1$};
 \end{tikzpicture}
 
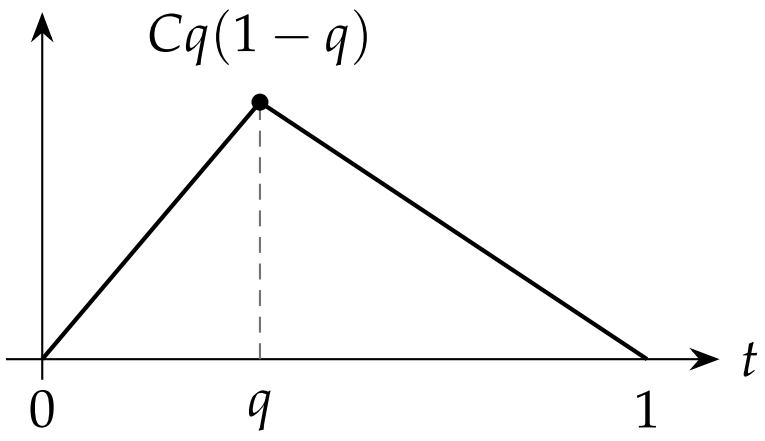
\captionof{figure}{The graph of $t\mapsto G(B_q(u,v),B_t(x,y))$
 for $x<y$. The position of its vertex determines the weight $q$.}
 \label{fig:triangle-profile}
\end{minipage}
\par\medskip

We now record that the affinity on these two intervals
actually characterizes the two-point generators together with the corresponding weights.

\begin{lemma}\label{lem:weights-corners}
Let $\rho\in A$ be non-Dirac, $x<y$ and $0<q<1$. If
$t\mapsto G(\rho,B_t(x,y))$ is affine on both $[0,q]$ and $[q,1]$,
then $\rho=B_q(u,v)$ for some $u<v$.
\end{lemma}
\begin{proof}
Take an optimal coupling $\pi$ of $\rho$ and $B_q(x,y)$. We can write
\[
 \pi=\rho_x\otimes\delta_x+\rho_y\otimes\delta_y,
\]
where $\rho_x+\rho_y=\rho$, $\rho_x(X)=1-q$ and $\rho_y(X)=q$.

Since the independent cost is affine in $t$, our assumption implies that
\[
 F(t):=W_p^p(\rho,B_t(x,y))
\]
is affine on both $[0,q]$ and $[q,1]$. Consider the two convex combinations
\[
 \begin{aligned}
  \pi_-&=\tfrac12(\rho\otimes\delta_x+\pi),\\
  \pi_+&=\tfrac12(\pi+\rho\otimes\delta_y).
 \end{aligned}
\]
Since taking marginals is linear, these are couplings of $\rho$ with $B_{q/2}(x,y)$ and
$B_{(1+q)/2}(x,y)$, respectively. By linearity of the transport cost
in the coupling and affinity of $F$, their costs are
\[
 \begin{aligned}
  \tfrac12\big(F(0)+F(q)\big)&=F(q/2),\\
  \tfrac12\big(F(q)+F(1)\big)&=F((1+q)/2).
 \end{aligned}
\]
Thus both couplings are optimal and hence ordered by
Lemma~\ref{lem:ordered-couplings}.

Now
$\pi_-=\rho_x\otimes\delta_x
 +\tfrac12\rho_y\otimes(\delta_x+\delta_y),$ 
whence
\[
 \supp\rho_y\times\{x,y\}\subseteq\supp\pi_-.
\]
Recall that the preorder restricts to a total order on $\supp\rho$
and hence also on $\supp\rho_y\subseteq\supp\rho$. If $\supp\rho_y$
contained two distinct points $v_1<v_2$, then both $(v_1,y)$ and
$(v_2,x)$ would belong to $\supp\pi_-$. Orderedness of $\pi_-$ would
thus imply $y\leq x$, contradicting $x<y$. Since $\rho_y(X)=q$, we
conclude that $\rho_y=q\delta_v$ for some $v$.

Applying the same argument to $
 \pi_+=\rho_y\otimes\delta_y
 +\tfrac12\rho_x\otimes(\delta_x+\delta_y)
$
gives $\rho_x=(1-q)\delta_u$ for some $u$.
Consequently, $\rho=B_q(u,v)$. Since $\rho$ is non-Dirac and the
original coupling $\pi$ is ordered, we have $u<v$.
\end{proof}

Thus, as promised, a single parametrized linear segment
$t\mapsto B_t(x,y)$ with $x<y$ suffices to distinguish the two-point
generators of $A$ and to recover their weights. However, working
with $G$ alone, we do not yet have such a segment at our disposal.
Indeed, even recognizing its interior points as two-point measures
is part of the very problem we are trying to solve.

In Section~\ref{subsec:generators}, we shall therefore use
Lemma~\ref{lem:weights-corners} indirectly. To each generator $\mu$
of $A$ we shall associate a family $\mathcal S_\mu$ of generators
defined in terms of $G$ alone. If $\mu$ is a two-point measure,
Lemma~\ref{lem:weights-corners} will force every member of
$\mathcal S_\mu$ to be a two-point measure with the same weights
as $\mu$. We shall then see how to detect the failure of this
rigidity for generators with larger support.

\subsection{Distinguishing the generators of an atom}\label{subsec:generators}

Write $g_\rho=G(\rho,\cdot)$ for $\rho\in\Pp(X)$.
To impose contact at the vertex in \eqref{eq:triangle-profile} without
first recognizing a two-point segment, we require the defect function
of the point of contact to be a summand of $g_\mu$.

\begin{definition}\label{def:contact}
For non-Dirac $\mu$, let $\mathcal S_\mu$ consist of all non-Dirac
$\sigma$ for which there exist $\eta\in\Pp(X)$ and $0<\lambda<1$
such that
\begin{equation}\label{eq:contact}
 g_\mu\ge\lambda g_\sigma+(1-\lambda)g_\eta,
\end{equation}
and with equality at a non-Dirac measure $\beta$ satisfying
$g_\mu=g_\beta+g_\gamma$ for some $\gamma\in\Pp(X)$.
\end{definition}

This definition uses only $G$. In particular, we do not require
$\mu=\lambda\sigma+(1-\lambda)\eta$.

The following lemma motivates why we defined $\mathcal S_\mu$ the way we did. 

\begin{lemma}\label{lem:contact-weight}
If $\mu=B_q(a,b)$ with $0<q<1$, then every $\sigma\in\mathcal S_\mu$
is of the form $B_q(u,v)$ with $u<v$.
\end{lemma}
\begin{proof}
Take $\eta,\lambda,\beta,\gamma$ as in Definition~\ref{def:contact}.
Since $G\ge0$, every zero of $g_\mu$ is also a zero of both $g_\beta$
and $g_\sigma$. Thus $\beta,\sigma\in A$ by \eqref{eq:double-polar}.

Along $t\mapsto B_t(a,b)$, the sum $g_\beta+g_\gamma=g_\mu$
is affine on each side of $q$. Both summands are concave, so each
is affine on both intervals. Lemma~\ref{lem:weights-corners} gives
$\beta=B_q(w,z)$ with $w<z$.

Now restrict \eqref{eq:contact} to $t\mapsto B_t(w,z)$. There is
equality at $q$ by contact at $\beta$ and at $0,1$ since all three
functions vanish at Dirac measures. The left-hand side is
affine on each side of $q$ by \eqref{eq:triangle-profile}, so
concavity of the right-hand side forces equality throughout.
As before, $g_\sigma$ is affine on both intervals and
Lemma~\ref{lem:weights-corners} gives the claim.
\end{proof}

\Needspace{10\baselineskip}
Recall that for a concave function $f:(0,1)\to\mathbb R$ and
$s\in(0,1)$, the left and right derivatives
\[
 f'_-(s):=\lim_{h\downarrow0}\frac{f(s)-f(s-h)}{h},
 \qquad
 f'_+(s):=\lim_{h\downarrow0}\frac{f(s+h)-f(s)}{h}
\]
exist and satisfy $f'_-(s)\geq f'_+(s)$. We say that $f$ has a
\emph{corner} at $s$ if this inequality is strict.

\begin{theorem}\label{thm:defect}
Let $\mu$ generate an atom $A$. Then $\supp\mu$ contains at least
three points if and only if there exists a family
$(\sigma_t)_{0<t<1}$ in $\mathcal S_\mu$ such that
\begin{enumerate}[(i)]
\item for every $\xi\in\Pp(X)$, the function
      $t\mapsto G(\sigma_t,\xi)$ is concave,
\item for every $s\in(0,1)$, the function
      $t\mapsto G(\sigma_t,\sigma_s)$ has a corner at $s$.
\end{enumerate}
\end{theorem}

\begin{proof}
We first prove the backward implication. Let $(\sigma_t)_{0<t<1}$
be a family in $\mathcal S_\mu$ satisfying (i) and (ii). Since $\mu$
generates an atom, it is non-Dirac. Suppose, towards a contradiction,
that $\mu=B_q(a,b)$ with $0<q<1$.

Recall from Section~\ref{subsec:orthogonality} that $A$ determines a
total preorder on $X$ up to reversal. We choose the orientation for
which $a<b$. By Lemma~\ref{lem:contact-weight}, we have
$\sigma_t=B_q(u_t,v_t)$ with $u_t<v_t$ for every $t\in(0,1)$.

Fix $s\in(0,1)$. By \eqref{eq:triangle-profile}, we have
\[
 \begin{aligned}
  G(\sigma_t,\sigma_s)
  &=G(B_q(u_t,v_t),B_q(u_s,v_s))\\
  &=q(1-q)\big(h_{u_tv_t}(v_s)-h_{u_tv_t}(u_s)\big).
 \end{aligned}
\]
By (ii), this function of $t$ has a corner at $t=s$.

We claim that this corner persists upon enlarging the interval
$[u_s,v_s]$. Indeed, for any $x\leq u_s<v_s\leq y$, adding the
corresponding increments of $h_{u_tv_t}$ and applying
\eqref{eq:triangle-profile} yields
\[
 \begin{aligned}
  &G(\sigma_t,B_q(x,u_s))+G(\sigma_t,\sigma_s)+G(\sigma_t,B_q(v_s,y))\\
  &\qquad=q(1-q)\big(h_{u_tv_t}(y)-h_{u_tv_t}(x)\big)\\
  &\qquad=G(\sigma_t,B_q(x,y)).
 \end{aligned}
\]
Denote the three summands on the left by $f_1(t),f_2(t),f_3(t)$,
respectively. By (i), all three functions are concave. Hence
$(f_i)'_-(s)\geq(f_i)'_+(s)$, $i=1,2,3$,
with strict inequality for $i=2$ by (ii). Adding these inequalities gives
$(f_1+f_2+f_3)'_-(s)>(f_1+f_2+f_3)'_+(s)$.
Thus $t\mapsto G(\sigma_t,B_q(x,y))$ also has a corner at $s$.

If $X$ admitted a smallest and a largest element with respect to our
preorder, we could choose the same pair $x,y$ for every $s\in(0,1)$.
In general, countably many pairs suffice.

Indeed, choose $x_n<y_n$ such that
\[
 h_{ab}(x_n)\longrightarrow\inf h_{ab}(X),
 \qquad
 h_{ab}(y_n)\longrightarrow\sup h_{ab}(X),
\]
taking either endpoint whenever attained. Then for every $s\in(0,1)$
there exists some $n\in\mathbb N$ such that
$x_n\leq u_s<v_s\leq y_n$.
By the preceding argument, every $s\in(0,1)$ is therefore a corner of
at least one of the countably many concave functions
$t\longmapsto G(\sigma_t,B_q(x_n,y_n))$.
Consequently, at least one of these functions must have uncountably
many corners.

This is impossible since a concave function $f$ has at most countably
many corners. Indeed, for $s<t$, concavity gives
$f'_+(s)\geq f'_-(t)$. Hence the open intervals
$\bigl(f'_+(s),f'_-(s)\bigr)$ corresponding to distinct corners $s$
are pairwise disjoint. Since each contains a rational number, there
are at most countably many corners.

Thus $\supp\mu$ contains at least three points.

\medskip\noindent
For the forward implication, suppose that $S=\supp\mu$ contains at
least three points. We have to construct a family $(\sigma_t)_{0<t<1}$
in $\mathcal S_\mu$ satisfying (i) and (ii).

Recall that $h_{ab}$ is injective on $S$. We may therefore choose
$z_0,z_1,z_2\in S$ such that
$h_{ab}(z_0)<h_{ab}(z_1)<h_{ab}(z_2)$.
Since these points need not themselves carry positive mass, we shall
work with three ordered compact subsets of $S$ of positive $\mu$-mass.

Choose open intervals $I_0<I_1<I_2$ with pairwise disjoint closures
such that $h_{ab}(z_i)\in I_i$ for $i=0,1,2$. By continuity of
$h_{ab}$, each $h_{ab}^{-1}(I_i)$ is an open neighbourhood of $z_i$
and hence has positive $\mu$-mass. By inner regularity, we may
therefore choose compact sets
$K_i\subseteq S\cap h_{ab}^{-1}(I_i)$ with $\mu(K_i)>0$.
In particular, $K_0<K_1<K_2$.

Recall from Definition~\ref{def:contact} that we need a non-Dirac
measure $\beta$ whose defect function is a summand of $g_\mu$. We
shall construct such a measure by collapsing the lower part of $\mu$
onto a single point $c\in S$. We wish to retain the freedom to
redistribute mass between $K_0$ and $K_1$ without affecting the
resulting measure, while ensuring that a positive amount of mass
remains strictly above $c$.

To this end, let $c$ maximize $h_{ab}$ on $K_1$, so that
$K_0<K_1\leq c<K_2$. Define on $S$
\[
 L(z)=\min\{z,c\},\qquad R(z)=\max\{z,c\},
\]
and put $\beta=R_\#\mu$ and $\gamma=L_\#\mu$.
Thus $R$ collapses the part of $\mu$ below $c$ onto $c$, leaving
the part above $c$ unchanged, while $L$ does the reverse. In
particular, both $\beta$ and $\gamma$ are non-Dirac.

The crucial observation is that $L(z)$ and $R(z)$ are simply $z$
and $c$ in some order. Consequently, for every $z\in S$ and $y\in X$,
\[
 d(L(z),y)^p+d(R(z),y)^p=d(z,y)^p+d(c,y)^p.
\]
Using this identity and the fact that both $L$ and $R$ preserve
order, we claim that
\begin{equation}\label{eq:clipping}
 g_\mu=g_\beta+g_\gamma.
\end{equation}

To see this, fix $\xi\in\Pp(X)$ and let $\pi$ be an optimal
coupling of $\mu$ and $\xi$. By Lemma~\ref{lem:ordered-couplings},
$\pi$ is ordered. Consider the couplings
$\pi_R=(R,\mathrm{id})_\#\pi$ and $\pi_L=(L,\mathrm{id})_\#\pi$
of $\beta$ and $\gamma$ with $\xi$, respectively. Since $R$ and $L$
are continuous and non-decreasing on $S$, both couplings are again
ordered. Indeed, applying either map to the first coordinate preserves
order, also on the closure of the image since $\leq$ is closed.

Moreover, every measure in $\Pp(X)$ supported on $S$ belongs to $A$
by \eqref{eq:orth} and \eqref{eq:double-polar}. In particular,
$\beta,\gamma\in A$, so both $\pi_R$ and $\pi_L$ are optimal by
Lemma~\ref{lem:ordered-couplings}.

Integrating the preceding pointwise identity against $\pi$, we
therefore obtain
\[
 \begin{aligned}
  &W_p^p(\beta,\xi)+W_p^p(\gamma,\xi)\\
  &\qquad=\int_{S\times X}
  \big(d(R(z),y)^p+d(L(z),y)^p\big)\,\mathrm d\pi(z,y)\\
  &\qquad=W_p^p(\mu,\xi)+W_p^p(\delta_c,\xi).
 \end{aligned}
\]
Similarly, integrating against the independent coupling $\mu\otimes\xi$
gives
\[
 P(\beta,\xi)+P(\gamma,\xi)=P(\mu,\xi)+P(\delta_c,\xi).
\]
Subtracting the first identity from the second and recalling that
$G(\delta_c,\xi)=0$, we conclude that
$G(\beta,\xi)+G(\gamma,\xi)=G(\mu,\xi)$.
Since $\xi$ was arbitrary, this proves \eqref{eq:clipping}.

We now construct the family $(\sigma_t)_{0<t<1}$ by keeping the part
of $\mu$ above $c$ fixed and redistributing the remaining mass between
$K_0$ and $K_1$. More precisely, put
$\nu=\mu|_{\{z>c\}}$, $m=\nu(X)$ and let
$\rho_i=\mu|_{K_i}/\mu(K_i)$ for $i=0,1$.
Since $K_0$ lies strictly below $c$ and $K_2$ strictly above it, we
have $0<m<1$. Define
\[
 \sigma_t=\nu+(1-m)\big((1-t)\rho_0+t\rho_1\big),
 \qquad 0<t<1.
\]
By construction, each $\sigma_t$ is non-Dirac and
$R_\#\sigma_t=\nu+(1-m)\delta_c=\beta$.

We claim that $\sigma_t\in\mathcal S_\mu$ for every $t\in(0,1)$.
To see this, fix $t\in(0,1)$. Since $\sigma_t$ has bounded density
with respect to $\mu$, we may choose $0<\lambda<1$ sufficiently
small that $\lambda\sigma_t\leq\mu$. Setting
$\eta=(\mu-\lambda\sigma_t)/(1-\lambda)$,
we obtain $\eta\in\Pp(X)$ and
$\mu=\lambda\sigma_t+(1-\lambda)\eta$.
By concavity of $G$ in its first argument, this gives
\[
 g_\mu\geq\lambda g_{\sigma_t}+(1-\lambda)g_\eta.
\]

In view of \eqref{eq:clipping}, it remains to show that equality
holds at $\beta$. Since $\mu$ and $\sigma_t$ agree above $c$, so
does $\eta$. Consequently,
$R_\#\mu=R_\#\sigma_t=R_\#\eta=\beta$.
For each $\rho\in\{\mu,\sigma_t,\eta\}$, the coupling
$(\mathrm{id},R)_\#\rho$ of $\rho$ and $\beta$ is ordered and hence
optimal by Lemma~\ref{lem:ordered-couplings}. Thus
$W_p^p(\rho,\beta)=\int_S d(z,R(z))^p\,\mathrm d\rho(z)$.
By linearity of the integral, we obtain
\[
 W_p^p(\mu,\beta)=\lambda W_p^p(\sigma_t,\beta)
 +(1-\lambda)W_p^p(\eta,\beta).
\]
The independent costs satisfy the same identity. Subtracting yields
\[
 G(\mu,\beta)=\lambda G(\sigma_t,\beta)+(1-\lambda)G(\eta,\beta),
\]
proving that $\sigma_t\in\mathcal S_\mu$.

It remains to verify (i) and (ii). Since the family
$(\sigma_t)_{0<t<1}$ is affine in $t$, condition (i) follows
immediately from concavity of $G$ in its first argument.

For (ii), fix $s\in(0,1)$. We now exploit the separation of $K_0$
and $K_1$. Let
$D=\{z\in S:h_{ab}(z)\geq\min_{K_1}h_{ab}\}$.
Since $K_0$ is compact and $D$ is closed and disjoint from $K_0$,
we have $\varepsilon:=\operatorname{dist}(K_0,D)>0$.
By construction, $\sigma_t(K_0)=(1-m)(1-t)$,
and all the remaining mass of $\sigma_t$ lies in $D$. Thus every
coupling of $\sigma_t$ and $\sigma_s$ must transport at least
$|\sigma_t(K_0)-\sigma_s(K_0)|=(1-m)|t-s|$
units of mass between $K_0$ and $D$. Consequently,
\[
 W_p^p(\sigma_t,\sigma_s)\geq(1-m)\varepsilon^p|t-s|,
\]
and hence
\[
 G(\sigma_t,\sigma_s)
 \leq P(\sigma_t,\sigma_s)-(1-m)\varepsilon^p|t-s|,
\]
with equality at $t=s$.

Since $t\mapsto P(\sigma_t,\sigma_s)$ is affine, the left derivative
of $t\mapsto G(\sigma_t,\sigma_s)$ at $s$ exceeds its right
derivative by at least $2(1-m)\varepsilon^p>0$.
Thus $t\mapsto G(\sigma_t,\sigma_s)$ has a corner at $s$. This
proves (ii) and completes the proof.
\end{proof}

\begin{corollary}\label{cor:defect}
Every bijection $\Phi:\Pp(X)\to\Pp(Z)$ preserving $G$, where $X,Z$
are geodesic Polish spaces, maps $A_2(X)$ onto $A_2(Z)$.
\end{corollary}
\begin{proof}
The zeros of $G$ determine the Dirac measures and the atoms.
Since $g_{\Phi(\rho)}\circ\Phi=g_\rho$, we have
$\Phi(\mathcal S_\mu)=\mathcal S_{\Phi(\mu)}$. Replacing
$\sigma_t$ by $\Phi(\sigma_t)$ and $\xi$ by $\Phi(\xi)$ leaves
the functions in Theorem~\ref{thm:defect} unchanged. Thus $\Phi$
preserves the two-point generators in both directions. These are
precisely the two-point measures by Lemma~\ref{lem:orthogonal}.
\end{proof}

\begin{proof}[Proof of Theorem~\ref{thm:main}]
Let $\Phi:\Pp(X)\to\Pp(Y)$ be an isometry. Since $X$ is geodesic,
so is $Y$ by \cite[Theorem~2(1)]{BMNN26}. Thus $\Phi$ maps
$\D(X)$ onto $\D(Y)$ by Theorem~\ref{thm:dirac} and hence
preserves $G$ by the argument at the beginning of this section.
Corollary~\ref{cor:defect} now gives the assertion.
\end{proof}

\begin{remark}\label{rem:cost-duality}
Interestingly, Artstein-Avidan, Sadovsky and Wyczesany~\cite[Theorem~1.3]{ASW23}
have shown that every order-reversing quasi-involution on a power set
is induced by a \emph{symmetric cost} (cf.\ Ore's representation of
Galois connections between power sets~\cite[Theorem~10]{Ore44}).
In fact, their construction requires only two values.

In our setting, the cost $-G$ arises naturally from optimal transport.
Varying the threshold as in~\cite[Section~3]{ASW23} gives a whole
family of polarities
\[
 \mathcal E^{\perp_\varepsilon}
 =\{\sigma:G(\sigma,\eta)\le\varepsilon
            \text{ for every }\eta\in\mathcal E\},\qquad\varepsilon\ge0.
\]
The polarity $\perp_0$ already determines the atoms of
Section~\ref{subsec:orthogonality}, but cannot distinguish between
different generators of the same atom. Indeed, these generators have
the same polar, so any permutation of them fixing all other measures
preserves $\perp_0$.

The full family, on the other hand, determines $G$ via
\[
 G(\sigma,\eta)
 =\min\{\varepsilon\ge0:\sigma\in\{\eta\}^{\perp_\varepsilon}\}.
\]
Thus Corollary~\ref{cor:defect} may equivalently be phrased as saying
that every bijection intertwining the polarities $\perp_\varepsilon$
for all $\varepsilon\ge0$ preserves two-point measures.
\end{remark}

\section{The isometry group in the quadratic case}\label{sec:group}

\begin{proof}[Proof of Theorem~\ref{thm:group}]
Recall that $X=Y\times_2 H$ and write a typical element of $X\times X$ as
\[
 \bigl((y,h),(z,k)\bigr),\qquad y,z\in Y,\quad h,k\in H.
\]
Let $\pi$ be a coupling of $\mu,\nu\in\Ptwo(X)$. Since $h-k$ has
mean $m_\mu-m_\nu$ with respect to $\pi$, the variance identity gives
\[
 \begin{aligned}
  \int_{X\times X}\|h-k\|^2\,\mathrm d\pi
  ={}&\|m_\mu-m_\nu\|^2\\
  &+\int_{X\times X}\|(h-m_\mu)-(k-m_\nu)\|^2\,\mathrm d\pi.
 \end{aligned}
\]
Applying the same orthogonal transformation $U\in\mathrm O(H)$ to both
centred Hilbert coordinates leaves the right-hand side unchanged.
Since the $Y$-coordinates are unaffected, we thus obtain a cost-preserving
bijection between the couplings of $\mu,\nu$ and those of
$\mathcal R_U(\mu),\mathcal R_U(\nu)$. Therefore, $\mathcal R_U$
is an isometry. Moreover, since $\mathcal R_U$ preserves the barycentre
of the Hilbert marginal, we have
\[
 \mathcal R_U\circ\mathcal R_V=\mathcal R_{UV}.
\]
Thus the maps $\mathcal R_U$ define an isometric action of
$\mathrm O(H)$ on $\Ptwo(X)$.

As a consequence of Theorem~\ref{thm:dirac}, every isometry of $\Ptwo(X)$
preserves the set of Dirac measures. Restriction to this set therefore
defines a surjective homomorphism
\[
 r:\Isom(\Ptwo(X))\longrightarrow\Isom(X),
\]
split by $f\mapsto f_\#$. Its kernel consists precisely of the isometries
fixing every Dirac measure. Since each $\mathcal R_U$ belongs to this
kernel, it remains to show that every $\Phi\in\ker r$ equals
$\mathcal R_U$ for a unique $U\in\mathrm O(H)$. By
Theorem~\ref{thm:rigidity}, we may assume that $H\neq\{0\}$.

Since $X$ contains a line but is not itself a line, it is not an
interval. By Theorem~\ref{thm:main} and \cite[Proposition~4.2]{ACL26},
$\Phi$ permutes the families
\[
 F_a=\{a\delta_x+(1-a)\delta_y:x,y\in X\},
 \qquad 0<a\leq\tfrac12.
\]
Write $\Phi(F_a)=F_{a'}$,
omitting the at most two weights for which $a$ or $a'$ equals
$\tfrac12$.

Put $s_a=\sqrt{a(1-a)}$. By \cite[Proposition~4.1]{ACL26} and the
variance identity, the coordinates
\[
 a\delta_{(y,h)}+(1-a)\delta_{(z,k)}
 \longmapsto \bigl((y,z),ah+(1-a)k,s_a(h-k)\bigr)
\]
identify $F_a$, equipped with its intrinsic length metric,
isometrically with
\[
 Y_a^2\times_2 H\times_2 H,
\]
where $Y_a^2$ denotes the weighted square of $Y$ with weights $a,1-a$.
Since $Y$ does not split off a line, neither does $Y_a^2$ by
\cite[Proposition~3.2]{FLS25}. Thus $H\oplus H$ is the maximal Hilbert
space factor. By uniqueness of the splitting
\cite[Theorem~1.1]{FLS25}, the restriction of $\Phi$ to $F_a$ is the
product of an isometry $T_a:Y_a^2\to Y_{a'}^2$ and an affine isometry
of $H\oplus H$.

The Dirac measure $\delta_{(y,h)}$ has coordinates $((y,y),h,0)$.
Since $\Phi$ fixes every Dirac measure, $T_a$ fixes the diagonal
pointwise and the affine isometry fixes $H\oplus\{0\}$ pointwise.
The latter is therefore linear and preserves the orthogonal complement
$\{0\}\oplus H$. Thus $\Phi$ takes the form
\[
 ((y,z),h,u)\longmapsto\bigl(T_a(y,z),h,U_a u\bigr)
\]
for some $U_a\in\mathrm O(H)$.

Fix $y_0\in Y$ and denote by $\nu_a(u)$ the measure with coordinates
$((y_0,y_0),0,u)$. Explicitly,
\[
 \nu_a(u)=a\delta_{\left(y_0,\frac{1-a}{s_a}u\right)}
 +(1-a)\delta_{\left(y_0,-\frac{a}{s_a}u\right)}.
\]
In particular, $\Phi(\nu_a(u))=\nu_{a'}(U_a u)$.
If $u=0$ or $v=0$, then $G(\nu_a(u),\nu_b(\pm v))=0$ since one of
the measures is Dirac. For non-zero $u,v$ with $\langle u,v\rangle\ge0$,
the two factors in
\eqref{eq:triangle-profile} for $G(\nu_a(u),\nu_b(v))$ are
$2\langle u,v\rangle/(s_as_b)$ and $\min\{a,b\}-ab$.
For $\nu_b(-v)$ we take the support points in reverse order, so the
first factor is unchanged and the second becomes
$\min\{a,1-b\}-a(1-b)=ab$ since $a,b<\tfrac12$.
Subtracting and using oddness in $v$, we obtain
\[
 \begin{aligned}
 &G(\nu_a(u),\nu_b(v))-G(\nu_a(u),\nu_b(-v))\\
 &\qquad=2c_{ab}\langle u,v\rangle,\qquad
 c_{ab}:=\frac{\min\{a,b\}-2ab}{s_as_b}>0.
 \end{aligned}
\]
Since $\Phi$ preserves $G$, we obtain
\[
 c_{ab}\langle u,v\rangle
 =c_{a'b'}\langle U_a u,U_b v\rangle.
\]
Taking $a=b$ and $u=v\ne0$ gives $a=a'$, since
\[
 c_{aa}=\frac{1-2a}{1-a}
\]
is strictly decreasing. Since $c_{ab}>0$, we now obtain
\[
 \langle u,v\rangle=\langle U_a u,U_b v\rangle
 \qquad\text{for all }u,v\in H.
\]
Taking $v=u$ gives $\|U_a u-U_b u\|^2=0$. Hence $U_a=U_b=:U$ for
all remaining weights.

Finally, $T_a$ is the identity by \cite[Proposition~5.1]{ACL26},
trivially so if $Y$ is a singleton. Thus $\Phi=\mathcal R_U$ on
every remaining $F_a$, hence by continuity on all two-point measures
and by \cite[Proposition~3.1]{ACL26} everywhere. Uniqueness of $U$
is immediate from the measures $\nu_a(u)$.
\end{proof}

\Needspace{8\baselineskip}
\section*{Acknowledgements}
I thank Alexander Lytchak for his encouragement and  helpful discussions.

I used ChatGPT (OpenAI) to test proof strategies, refine arguments, and
search the literature.
I take full responsibility for the mathematical content and final text.

\end{spacing}

{\small\raggedright
\bibliographystyle{alpha}
\bibliography{convex_simple}
}
\enlargethispage*{5pt}
\par\medskip
{\footnotesize\noindent
\resizebox{\linewidth}{!}{\textsc{Karlsruher Institut f\"ur Technologie, Fakult\"at f\"ur Mathematik,
Englerstr. 2, 76131 Karlsruhe, Germany}}\par
\noindent\textit{Email addresses:} \texttt{david.lenze@kit.edu}, \texttt{math@davidlenze.uk}\par
}
\end{document}